\documentclass{article}
\usepackage{graphicx}
\usepackage{amssymb}
\usepackage{amsmath}
\usepackage{amsthm}
\usepackage{amscd}
\usepackage{epsfig}
\usepackage{color,xcolor}
\usepackage{mathrsfs}
\usepackage[colorlinks=true]{hyperref}
\numberwithin{equation}{section}
\newtheorem{theorem}{Theorem}[section]
\newtheorem{corollary}[theorem]{Corollary}

\newtheorem{lemma}[theorem]{Lemma}
\newtheorem{proposition}[theorem]{Proposition}

\newtheorem*{ca}{Condition A}

\theoremstyle{definition}
\newtheorem{definition}[theorem]{Definition}
\newtheorem{remark}[theorem]{Remark}

\newcommand{\Reg}{\mathrm{Reg}}

\newcommand{\proj}{\mathrm{proj}}

\newcommand{\ox}{(\varpi,x)}
\newcommand{\OX}{\mathscr{Q}\times \mathscr{X}}
\newcommand{\oxinOX}{(\varpi,x)\in\mathscr{Q}\times \mathscr{X}}
\newcommand{\oinO}{\varpi\in\mathscr{Q}}

\newcommand{\ld}{\lambda}

\newcommand{\LEs}{L(\mathscr{Q},\textbf{C}(\mathscr{X}))}
\newcommand{\LE}{\mathbf L(\mathscr{Q},\textbf{C}(\mathscr{X}))}

\newcommand{\LEsa}{L(\mathscr{Q},\textbf{C}^{0,\theta}(\mathscr{X}))}
\newcommand{\LEa}{\mathbf L(\mathscr{Q},\textbf{C}^{0,\theta}(\mathscr{X}))}
\newcommand{\LEra}{\mathbf L(\mathscr{Q},\textbf{C}^{r,\theta}(\mathscr{X}))}
\newcommand{\LEsra}{ L(\mathscr{Q},\textbf{C}^{r,\theta}(\mathscr{X}))}

\newcommand{\EMP}{ EM_\mathbb P(\mathscr{Q})}

\newcommand{\MPOX}{\mathcal M_\mathbb P(\OX)}
\newcommand{\MP}{\mathcal M_\mathbb P(\Phi)}
\newcommand{\MpP}{\mathcal M_{\mathbb P}^{p}(\Phi)}
\newcommand{\MEP}{\mathcal M^e_\mathbb P(\Phi)}

\title{Ergodic optimization for random dynamical systems}
\author{Dandan Cheng\\
	\small Shanxi Normal University
	\small Email: iamchengdandan@163.com\\
	Zhiming Li\\
	\small  Northwest University, 
	\small Email: china-lizhiming@163.com\\
	Dingxuan Tang\\
	\small  College of Science, Northwest A \& F University,\\
	\small Email: usagi.tang@gmail.com\\
	Yiwei Zhang\\
	\small Anhui University of Science and Technology,\\ 
	\small Email: zhangyw@aust.edu.cn, yiweizhang831129@gmail.com}

\begin{document}
	
	\maketitle
	\renewcommand{\thefootnote}{}
	
	\begin{abstract}
		We develop an ergodic optimization theory for continuous random dynamical systems on compact metric spaces. Given a continuous random dynamical system $\varphi$ associated with a Lebesgue probability space $(\mathscr{Q},\mathscr{F},\mathbb{P})$, we introduce the notion of maximal ergodic averages and establish several equivalent characterizations in terms of invariant measures and orbit averages. In particular, we prove the existence of maximizing measures and establish a connection between maximal spatial averages and fiberwise time averages.
		
		Working in the Banach space $\LE$ of continuous random functions, we prove that maximizing measures are generically unique. We further establish an inverse optimization result by showing that every ergodic invariant measure can be uniquely maximized by a suitable continuous random function. If the base measure is purely atomic and the system satisfies Condition A, we show that generic maximizing measures have full support in the sense that $\operatorname{supp}(\mu_\varpi)=\mathscr{X}$ for $\mathbb{P}$-a.e. $\varpi\in\mathscr{Q}.$
		
		Finally, we study zero-temperature limits of equilibrium states
		on a random compact invariant bundle $\mathscr E$.
		Let $\psi\in V^\pm(\varphi)$ and suppose that equilibrium states
		for $t\psi$ exist for all $t>1$ and that the relative pressure
		is finite for some $t_0\psi$ with $t_0>1$.
		Then every accumulation point of these equilibrium states as
		$t\to\infty$ maximizes the integral of $\psi$ on $\mathscr E$.
		If the fiber entropy map is upper semi-continuous, each such
		accumulation point also has maximal fiber entropy among all
		maximizing measures on $\mathscr E$.

	\end{abstract}
	
	\setcounter{tocdepth}{1}
	\tableofcontents

	\section{Introduction}
	
	\medskip
	The study of random dynamical systems dates back to the pioneering work of Ulam and von Neumann in 1945 \cite{Ulam1945}. Random dynamical systems provide a natural framework for describing dynamical phenomena subject to stochastic perturbations or randomly varying environments. As an interdisciplinary field combining ideas from dynamical systems and probability theory, the theory of random dynamical systems has developed into a rich and active area of research.

	Ergodic theory for random dynamical systems aims to understand their long-term statistical behavior \cite{Arnold98, Kifer06, Kb}. Among the most powerful tools in this area is thermodynamic formalism, which provides a framework for studying statistical properties through concepts originating in statistical mechanics \cite{Ruell,Ur1}. In the random setting, thermodynamic formalism focuses primarily on the notions of pressure and equilibrium states \cite{Bog93,Kifer01,Ur3}. The pressure function generalizes topological entropy and captures the exponential growth rates of dynamically relevant quantities, while equilibrium states are invariant measures maximizing a combination of entropy and potential energy. These measures play a fundamental role in describing the asymptotic statistical behavior of random dynamical systems.

	The relationship between thermodynamic formalism and Sinai–Ruelle–Bowen (SRB) measures is profound \cite{Alves,Ba,Bowen}. SRB measures describe the asymptotic statistical behavior of typical trajectories and are therefore regarded as physically relevant invariant measures \cite{Young2002}. In many situations, SRB measures can be characterized as equilibrium states associated with suitable potentials \cite{Liu1,Young2}. This connection enables the methods of thermodynamic formalism to be applied to the study of SRB measures and, conversely, provides a deeper understanding of equilibrium states through the theory of SRB measures \cite{Liu2}.

	Another active topic in smooth ergodic theory is ergodic optimization, which originated in the 1990s and is closely related to thermodynamic formalism. Let $(X,T)$ be a topological dynamical system, where $(X,d)$ is a compact metric space and $T: X\to X$ is continuous. Let $M_T$ and $M_T^e$ denote the collections of all $T$-invariant and ergodic Borel probability measures, respectively. For a continuous potential $\psi: X\to\mathbb{R}$, the \emph{maximal ergodic average} is defined by

	\begin{equation}\label{equ:ergodicsup}
		\alpha(\psi):=\sup_{\nu\in\mathcal{M}_{T}}\int \psi d\nu.
	\end{equation}
	The central problem of ergodic optimization is to investigate the invariant measures attaining this supremum. Such measures are called \emph{maximizing measures}. Ergodic optimization has deep connections with thermodynamic formalism, Lagrangian dynamics, multifractal analysis, and control theory. We refer the reader to the surveys by Jenkinson \cite{jenkinson2006,Jenkinson2019}, as well as the related works \cite{MR2307883,MR4905040,MR1709845,MR2600778,MR4242318}, and the references therein for a comprehensive overview of the subject.

	In this paper, we study the theory of ergodic optimization of continuous random dynamical systems. Let $\varphi$ denote a continuous random dynamical system on a compact metric space $(X,d)$ over a Lebesgue probability space $(\mathscr{Q},\mathscr{F},\mathbb P)$. We introduce a notion of maximal ergodic average for random dynamical systems and develop a corresponding ergodic optimization theory. Our results cover the following aspects on ergodic optimization for random dynamical systems.
	\begin{itemize}
		\item Various equivalent characterizations of the maximal ergodic average, and the well-posed  existence of maximizing measures. %These are extensions of \eqref{equ:ergodicsup} for random dynamical systems;
		In the framework of random dynamical systems, an analogous relationship to  \eqref{equ:ergodicsup} has been rigorously developed.
		\item $\LE$-generic uniqueness of the maximizing measures and its inverse problem;
		\item $\LE$-generic full support property for maximizing measures;  
		\item Zero temperature limits of equilibrium states and maximizing measures.
	\end{itemize}
	Unlike deterministic dynamical systems, the base is given as a probability space without a prescribed topology. We use the narrow topology, in which convergence is tested against functions that are measurable on the base and continuous on the fibers. Moreover, expansiveness differs from deterministic ones due to the randomness or inconsistency of the “expansive coefficient."  Therefore, the development of an ergodic optimization theory for random dynamical systems is nontrivial and additional efforts are required.  
	
	More precisely, by involving the measurability of the fiber-wise average of certain functions and dealing with the absence of smoothness assumptions in the random continuous function with respect to $\varpi$. In Lemma~\ref{lem1}, we establish the measurability and integrability of the three functions of $\varpi$ introduced in Section~3. Proposition~\ref{LU-alpha=beta=gamma=delta} establishes the equality
	\(\alpha(\psi)=\beta(\psi)=\gamma(\psi)=\delta(\psi).
	\)
	
	For a deterministic topological dynamical system $T$, the uniqueness of maximizing measures occupies a pivotal position within ergodic optimization. For example, the $\psi$-maximizing measure is guaranteed to be unique for generic $\psi$ drawn from a suitable function spaces \cite{jenkinson2006}. Random dynamical systems, influenced by factors like random parameter perturbations and environmental influences, pose challenges in analyzing maximizing measures due to their multiple behaviors and outcomes. Suitable random function spaces are significant as they can incorporate random elements structurally, providing more analytical tools and a better capture of the system's key features. Our research shows that even in these complex systems, the generic uniqueness of maximizing measures holds for functions from appropriate random function spaces. This finding implies that, despite the added layer of complexity introduced by randomness, there is still order and structure in the systems.
	
	Inversely, it follows from Jenkinson \cite{MR2226487} and Morris \cite{MR3083190} that every ergodic invariant measure $\mu\in\mathcal{M}^{e}_{T}$ can be uniquely maximized by some continuous map $\psi$. We show that this inverse uniquely maximizing property also holds in the random dynamical systems setting. In fact, we show that every ergodic and invariant measure for $\varphi$ can be uniquely maximized by some continuous random functions, see Theorem \ref{them4.9}.% and \ref{the4.10}. 
	
	We further use Huang-Lian-Lu's idea \cite{huang19} (see also \cite{HLZ}) defining random periodic measures. By the hypothesis that the random periodic measure is dense in the set of all invariant measures with respect to the narrow topology, we prove that the maximizing measure of generic continuous random function has full support in the sense that $\operatorname{supp}(\mu_\varpi)=\mathscr{X}$ for $\mathbb{P}$-a.e. $\varpi\in\mathscr{Q}$, see Theorem \ref{4.10}. This indicates that these measures are dispersed throughout the entire space. In deterministic systems, the analysis of periodic orbits and invariant measures hinges upon the exact recurrence of trajectories and time-invariant statistical distributions. By contrast, in random systems, periodicity manifests itself only as the periodicity of the image of random points under the skew product transformation (Definition \ref{defper}), while individual fibers lack both periodicity and invariance. Given that the support of a random measure is a random set (Definition \ref{defsupp}), the divergence of analytical approaches between random and deterministic systems becomes even more pronounced.

	Finally, we discuss the zero temperature limits of equilibrium states and their connections with maximizing measures for random dynamical systems. In the treatment of zero  temperature limits of equilibrium states, expansiveness is crucial. In random systems, expansiveness differs significantly from deterministic ones due to the randomness or inconsistency of the ``expansive coefficient." In this paper, under the strongly expansive condition, we have established a connection between the zero temperature limits of equilibrium states and maximizing measures. 
	
	We hope that these results will serve to stimulate further research in ergodic optimization in the direction of understanding the maximizing measures of random dynamical system, with the ultimate goal of extending the typically periodic(or zero entropy) optimization results such as \cite{MR1841880,Co16,Mo08,MR3567264,HLMXZ19,MR4687334,MR4865232,GS22} to the context of random dynamical systems.  In the long run, we hope that these developments will further enrich the smooth ergodic theory of random dynamical systems.
	
	The organization of this article is as follows. In Section \ref{sec:prelinimaries}, we review the theory of random dynamical systems, invariant measures, periodic measures, the random functions, random expansiveness and specification. These ingredients are used in Section \ref{sec:maximingmeasures} to define the maximizing measures and maximum ergodic averages, and shown to be equivalent when the random function $\psi$ is continuous. In Section \ref{sec:genericuniqueness} we show that for generic random function, the set consisting of all $\psi$-maximizing measures reduces to a single element. 
	In Section \ref{sec:uniquelymaximized}, we show that every $\mu\in\mathcal M_{\mathbb P}^{e}(\Phi)$ is the unique maximizing measure of some $\psi\in\mathbf L(\mathscr Q,C(\mathscr X))$. More generally, if $\mathcal M_{\mathbb P}^{e}(\Phi)$ is closed, then for every non-empty set $S\subset\mathcal M_{\mathbb P}^{e}(\Phi)$, there exists a single potential, whose set of maximizing measures is $\overline{\operatorname{co}}(S)$(Theorem~\ref{them4.9}). In Section \ref{sec:fullysupported}, we prove that if $\mathbb P$ is purely atomic and $\varphi$ satisfies Condition~A, then a generic $\psi\in\mathbf L(\mathscr Q,C(\mathscr X))$ admits a unique maximizing measure $\mu$, and $\operatorname{supp}(\mu_\varpi)=\mathscr X$ for $\mathbb P$-a.e. $\varpi$ (Theorem~\ref{4.10}). In Section \ref{sec:zerotemperaturelimits}, we study the zero-temperature limits of equilibrium states. Let $\psi\in V^\pm(\varphi)$ and suppose that an equilibrium state $\mu_{t\psi}\in K_{\mathscr E}$ exists for every $t>1$ and that $\Pi_\Phi(t_0\psi)<\infty$ for some $t_0>1$. We show that every narrow accumulation point of $\mu_{t\psi}$ as $t\to\infty$ belongs to $\mathcal M_{\max,\mathscr E}(\psi)$ (Theorem~\ref{thmm7.4}). If, in addition, the fiber entropy map is upper semi-continuous on $ K_{\mathscr E}$, each such point also maximizes fiber entropy on $\mathcal M_{\max,\mathscr E}(\psi)$ (Theorem~\ref{pro7.5}).

	\section{Preliminaries}\label{sec:prelinimaries}
	To study ergodic optimization in the setting of continuous random dynamical systems, several key concepts are required: the definition of a random dynamical system, which includes the concept of invariant measures and their associated supports; the structure of random function spaces, essential for analyzing measurable and continuous observables; properties of random expansiveness and random specification, which govern the system's sensitivity to perturbations and shadowing behavior; the characterization of random periodic measures, which is a concept that captures a fundamental distinction between random and deterministic systems.

	\subsection{Random dynamical systems}
	
	Let $(\mathscr{Q}, \mathscr{F}, \mathbb{P})$ be a Lebesgue space, and let $\vartheta: \mathscr{Q} \to \mathscr{Q}$ denote an invertible measure-preserving transformation. Let $(\mathscr{X}, d)$ stand for a compact metric space endowed with its Borel $\sigma$-algebra $\mathscr{B}$.
	
	A random dynamical system (RDS) on
	$(\mathscr{X},d)$ over
	$(\mathscr{Q},\mathscr{F},\mathbb{P},\vartheta)$
	is generated by a measurable map
	$\varphi:\mathscr{Q}\times\mathscr{X}\to\mathscr{X}$.
	For each $\varpi\in\mathscr{Q}$, write
	$\varphi_\varpi = \varphi(\varpi, \cdot):\mathscr{X}\to \mathscr{X}$, and define
	\[
	\varphi_\varpi^0=\operatorname{id}_{\mathscr{X}},
	\qquad
	\varphi_\varpi^n
	=\varphi_{\vartheta^{n-1}\varpi}\circ\cdots\circ
	\varphi_{\vartheta\varpi}\circ\varphi_\varpi,
	\quad n\geqslant 1.
	\]
	Then the cocycle property $\varphi_\varpi^{n+m}
	=\varphi_{\vartheta^m\varpi}^{n}
	\circ\varphi_\varpi^m$
	holds for all $\varpi\in\mathscr{Q}$ and
	all integers $n,m\geqslant 0$. A RDS $\varphi$ is said to be continuous (resp. $ \textbf C^k$) if the map $\varphi_\varpi$ is continuous (resp. $\textbf C^k$) for every $\varpi \in \mathscr{Q}$.
	
	The skew product system of RDS $\varphi$ is a measurable transformation $\Phi: \OX \to \OX$ satisfying
	\[
	\Phi(\varpi, x) = (\vartheta(\varpi), \varphi(\varpi, x)).
	\]
	Let $\MPOX$ be the collection of all probability measures on $\mathscr{Q} \times \mathscr{X}$ admitting marginal $\mathbb{P}$, that is, $\mu \in \MPOX$ is equivalent to $\mu$ is a probability measure and $\mathbb{P} = \proj_\mathscr{Q}^* \mu := \mu \circ \proj_\mathscr{Q}^{-1}$, where $\proj_\mathscr{Q}: \mathscr{Q} \times \mathscr{X} \to \mathscr{Q}$ is the natural projection. Let $\MP$ denotes the collection of all $\Phi$-invariant measures in $\MPOX$, in other words, a measure $\mu$ belongs to $ \MP$ precisely when $\mu \in \MPOX$ and $\Phi^* \mu = \mu$. Let $\MEP$ denotes the collection of all $\Phi$-ergodic measures in $\MP$, in other word, $\mu \in \MEP$ if and only if $\mu \in \MP$ and for any $E \in \mathscr{F} \times \mathscr{B}$ with $\Phi^{-1}(E) = E$, then $\mu(E) = 1$ or $\mu(E) = 0$. 
	Throughout the paper, $\varphi$ is a continuous random dynamical system on the compact metric space $\mathscr X$. Write $\pi(\varpi,x)=\varpi$ and $\nu(h)=\int h\,d\nu$. The narrow topology on $\mathcal M_{\mathbb P}(\mathscr Q\times\mathscr X)$ is the coarsest topology for which $\nu\mapsto\nu(h)$ is continuous for every $h\in\mathbf L(\mathscr Q,C(\mathscr X))$ (Definition~\ref{randomcontinuousfunction}).
	
	The space $\mathcal M_{\mathbb P}(\mathscr Q\times\mathscr X)$ is compact in this topology \cite[page 15 and page 19]{Bog93}. Since $\mathscr Q$ is a Lebesgue probability space, $\mathcal F$ is countably generated modulo $\mathbb P$-null sets. A countable generating algebra on the base and a countable dense subset of $C(\mathscr X)$ give a countable dense set of simple functions in $\mathbf L(\mathscr Q,C(\mathscr X))$. For every $\nu\in\mathcal M_{\mathbb P}(\mathscr Q\times\mathscr X)$ we have $|\nu(h)|\leqslant\|h\|_{\mathbb P}$, so the corresponding countable family of integrals determines the narrow topology and separates measures. Furthermore, $h\circ\Phi\in\mathbf L(\mathscr Q,C(\mathscr X))$ and $\|h\circ\Phi\|_{\mathbb P}\leqslant\|h\|_{\mathbb P}$. In particular, $\mathcal M_{\mathbb P}(\Phi)$ is compact and metrizable.
	
	By the disintegration theorem, for each $\mu\in\MPOX$,
	there exists a family of probability measures
	$\{\mu_\varpi\}_{\varpi\in\mathscr{Q}}$ on $\mathscr{X}$,
	unique up to a $\mathbb{P}$-null set, such that
	$\varpi\mapsto\mu_\varpi(B)$ is measurable for every
	$B\in\mathscr{B}$ and
	\(
	\mu(A)=\int_{\mathscr{Q}}\mu_\varpi(A_\varpi)
	\,d\mathbb{P}(\varpi)
	\)
	for every $A\in\mathscr{F}\otimes\mathscr{B}$, where $A_\varpi=\{x\in\mathscr{X}:(\varpi,x)\in A\}.$
	We write $d\mu(\varpi,x)=d\mu_\varpi(x)\,d\mathbb{P}(\varpi).$
	
	The set-valued map $A:\mathscr{Q}\rightarrow2^\mathscr{X}$ defined by $\varpi\mapsto A_\varpi$ with $A_\varpi$ closed for all $\varpi\in\mathscr{Q}$, is called a random closed set if for each $x\in \mathscr{X}$ the map $\varpi\mapsto d(x,A_\varpi)$ is measurable, where $d(x,A_\varpi):=\inf\{d(x,y):y\in A_\varpi\}$. 
	%Recall definition and properties of random closed set ....
	\begin{definition}\label{defsupp}  \cite[Definition 1.6.4]{Arnold98}
		Let $\mu\in\MPOX$, 
		\begin{itemize}
			\item[(i)] Let $S\in\mathcal F\otimes\mathcal B$, $\mu$ is termed to be supported by the set $S$, if $\mu(S)=1$, equivalently if $\mu_\varpi(S_\varpi)=1$ for $\mathbb{P}$-$a.e.$ $\varpi$,
			\item[(ii)]  
			The support of $\mu$, denoted $\operatorname{supp}(\mu)$, is the set-valued map $$\varpi\mapsto C_\varpi:=\begin{cases}\operatorname{supp}(\mu_\varpi)\ \,\,\,\,\,\,\,\,\,\,\,\,\,\varpi\in \mathscr{Q}_\mu^c,\\
				\mathscr{X}\,\,\,\,\,\,\,\,\,\,\,\,\,\,\,\,\,\,\,\,\,\,\,\,\,\,\,\,\,\,\,\,\,\,\varpi\in \mathscr{Q}_\mu.\\
			\end{cases}
			$$
		\end{itemize}
		Here $\mathscr{Q}_\mu\in\mathscr{F}$ is a $\mathbb{P}$-null set,  $\mu_\varpi$ is a probability measure for all $\varpi\notin\mathscr{Q}_\mu $ and $ \mathscr{Q}_\mu^c$ is the complement of $\mathscr{Q}_\mu$. For $\varpi\notin\mathscr Q_\mu$, $x\in\mathscr X$ and $r>0$, we have
		\[
		d(x,C_\varpi)<r\,\Longleftrightarrow\, \mu_\varpi(B(x,r))>0 .
		\]
		Since $C_\varpi=\mathscr X$ on $\mathscr Q_\mu$, $\operatorname{supp}(\mu)$ is a random compact set. As $\vartheta$ is invertible, \(
		\mu\in\mathcal M_{\mathbb P}(\Phi) \,\Longleftrightarrow\,
		(\varphi_\varpi)_*\mu_\varpi=\mu_{\vartheta\varpi}\,\text{for $\mathbb P$-a.e. $\varpi$.}
		\)
		If $\mu\in\mathcal M_{\mathbb P}(\Phi)$, by continuity of $\varphi_\varpi$ and compactness of $C_\varpi$, we have that $\varphi_\varpi(C_\varpi)=C_{\vartheta\varpi}$ almost surely.
		
		We say that $\mu$ has full support if
		\(
		\operatorname{supp}(\mu_\varpi)=\mathscr{X}
		\,\text{for $\mathbb{P}$-a.e. }
		\varpi\in\mathscr{Q}.
		\)
	\end{definition}
	
	\subsection{Random functions}
	
	In this subsection, we introduce various types of space of random functions, including random continuous functions $\LE$, random H$\ddot{\mbox{o}}$lder functions $\LEa$ and random smooth functions $\LEra$.
	
	\subsubsection{Random continuous functions}
	\begin{definition}\label{randomcontinuousfunction}
		Let $\LEs$ denote the collection of all measurable functions $\psi: \OX \to \mathbb{R}$ satisfying the following conditions:
		\begin{itemize}
			\item[(i)] the function $\psi_\varpi = \psi(\varpi, \cdot): \mathscr{X} \to \mathbb{R}$ is continuous for $\mathbb{P}$-a.e. $\varpi \in \mathscr{Q}$,
			\item[(ii)] $||\psi||_\mathbb{P} := \int ||\psi_\varpi||_\infty \, \mathrm{d} \mathbb{P} < \infty$,
		\end{itemize}
		where $||\psi_\varpi||_\infty = \sup_{x \in \mathscr{X}} |\psi_\varpi(x)|$. Let $\LE$ be the quotient set $\LEs \mod ||\cdot||_\mathbb{P}$, in other word, the collection of all equivalence classes of elements in $\LEs$ which is to say that $\psi, h \in \LEs$ are identified if $||\psi - h||_\mathbb{P} = 0$. Note that $(\LE, ||\cdot||_\mathbb{P})$ forms a Banach space (see\cite[page 14]{Bog93}).
	\end{definition}
	
	\subsubsection{Random H$\ddot{\mbox{o}}$lder and smooth functions}
	\begin{definition}\label{aholder} For any $0<\theta \leqslant 1$, let $\LEsa$ denote the collection of all measurable functions $\psi: \OX \to \mathbb{R}$, satisfying
		\begin{itemize}
			\item[(i)] $K: \mathscr{Q} \to \mathbb{R}$, $\varpi \mapsto K_\varpi$ is a measurable function, where $K_\varpi=\sup\limits_{x\neq x^{\prime}}\frac{|\psi(\varpi,x)-\psi(\varpi,x^{\prime})|}{ d\left(x, x^{\prime}\right)^{\theta}}$. 
			\item[(ii)]
			$||\psi||_\mathbb{P}^\theta :=||\psi||_\mathbb{P}+\int  K_\varpi  \, \mathrm{d} \mathbb{P}< \infty$.
		\end{itemize}
		Define $\LEa$ as the quotient space of $\LEsa$ modulo the equivalence relation induced by the norm $||\cdot||_\mathbb{P}^\theta$. 
	\end{definition}
	\begin{definition}\label{def2.4}
		Suppose that $\mathscr{X}$ is a compact smooth
		manifold of dimension $m$. Let $r\in\mathbb{N}$,
		$r\geqslant1$, and $0<\theta\leqslant1$.
		Fix a finite smooth atlas
		$\{(U_i,\kappa_i)\}_{i=1}^{N}$ of $\mathscr{X}$
		and open sets $V_i$ such that
		$\overline{V_i}\subset U_i$ and
		$\mathscr{X}=\bigcup_{i=1}^{N}V_i$.
		Set $W_i=\kappa_i(V_i)$.
		
		Let $\LEsra$ denote the collection of measurable
		functions $\psi:\OX\to\mathbb{R}$ satisfying
		the following conditions:
		\begin{itemize}
			
			\item[(i)]
			$\psi_\varpi:=\psi(\varpi,\cdot)$ is of class
			$C^r$ for $\mathbb{P}$-a.e.
			$\varpi\in\mathscr{Q}$.
			
			\item[(ii)]
			The function $K:\mathscr{Q}\to[0,\infty)$,
			$\varpi\mapsto K_\varpi$, is measurable, where
			\[
			K_\varpi
			:=\max_{1\leqslant i\leqslant N}
			\sup_{\substack{z,z'\in W_i\\z\neq z'}}
			\frac{
				\|D^r\psi_{\varpi,i}(z)
				-D^r\psi_{\varpi,i}(z')\|
			}{
				|z-z'|^\theta
			},
			\]
			with $\psi_{\varpi,i}
			=\psi_\varpi\circ\kappa_i^{-1}$.
			
			\item[(iii)] $\|\psi\|_{\mathbb{P}}^{r,\theta}
			:=\int_{\mathscr{Q}}
			\left(\|\psi_\varpi\|_{C^r}+K_\varpi\right)
			\,d\mathbb{P}(\varpi)<\infty,$
			where $$\|\psi_\varpi\|_{C^r}
			:=\max_{1\leqslant i\leqslant N}
			\sum_{j=0}^{r}
			\sup_{z\in W_i}
			\|D^j\psi_{\varpi,i}(z)\|.$$
			
		\end{itemize}
		Here $D^0\psi_{\varpi,i}=\psi_{\varpi,i}$,
		and the derivatives are endowed with the usual
		operator norms. On the exceptional null set
		in (i), we set $\psi_\varpi=0$.
	\end{definition}
	
	Let $\LEra$ be the quotient set of $\LEsra \mod ||\cdot||_\mathbb{P}^{r,\theta}$. When equipped with the norm $\|\cdot\|_{\mathbb {P}}^{r,\theta},$ the space $\LEra$ forms a Banach space.

	\subsection{Random expansiveness and specification}
	Based on the measurability, expansiveness, and consistency of the fiber map $\varphi(\varpi)$, we will now discuss the expansiveness of RDS $\varphi$, which can be found in \cite{V.M.Gundlach2000}.
	
	Let $\mathscr{E}\in\mathscr{F}\otimes\mathscr{B}$
	have nonempty compact fibers $\mathscr{E}_\varpi
	:=\{x\in\mathscr{X}:(\varpi,x)\in\mathscr{E}\}.$
	Assume that $\varphi_\varpi:\mathscr{E}_\varpi
	\to\mathscr{E}_{\vartheta\varpi}$
	is a homeomorphism for $\mathbb{P}$-a.e. $\varpi$.
	For each $n\geqslant1$, define
	\[
	\varphi_\varpi^{-n}
	:=\left(\varphi_{\vartheta^{-n}\varpi}^{n}\right)^{-1}.
	\]
	For any integers $m,n\in\mathbb{Z}$ with $m<n$
	and any positive random variable
	$\varepsilon=\varepsilon(\varpi)$,
	we define a family of metrics
	$d_{\varepsilon;m,n}^{\varpi}$ on
	$\mathscr{E}_\varpi$ by
	\[
	d_{\varepsilon;m,n}^{\varpi}(y,z)
	:=\max_{m\leqslant k<n}
	\frac{d(\varphi_\varpi^k y,\varphi_\varpi^k z)}
	{\varepsilon(\vartheta^k\varpi)},
	\qquad y,z\in\mathscr{E}_\varpi.
	\]
	
	\begin{definition}\label{def2.6}
		The RDS $\varphi$ is said to be expansive
		if there exist a $\vartheta$-invariant measurable
		subset $\widetilde{\mathscr{Q}}\subseteq\mathscr{Q}$
		with $\mathbb{P}(\widetilde{\mathscr{Q}})=1$
		and a positive random variable
		$\varepsilon_0:\mathscr{Q}\to(0,\infty)$,
		called an expansivity characteristic,
		such that for every $\varpi\in\widetilde{\mathscr{Q}}$
		and any two distinct points
		$y,z\in\mathscr{E}_\varpi$,
		there exists an integer $i\in\mathbb{Z}$ satisfying
		\[
		d(\varphi_\varpi^i y,\varphi_\varpi^i z)
		>\varepsilon_0(\vartheta^i\varpi).
		\]
	\end{definition}
	Let $\varepsilon=\varepsilon(\varpi)$ be any positive
	random variable and let $n=n(\varpi)$ be an
	$\mathbb{N}$-valued random variable satisfying
	$n\geqslant1$. Define
	\[
	\alpha_n^{(\varepsilon)}(\varpi)
	:=\sup\left\{
	d(y,z):y,z\in\mathscr{E}_\varpi,\,
	d_{\varepsilon;-n(\varpi),n(\varpi)}^\varpi(y,z)
	\leqslant1
	\right\}.
	\]
	\begin{definition}
		An expansive RDS $\varphi$ is said to be
		strongly expansive with respect to
		an expansivity characteristic $\varepsilon_0$
		if there exists a constant $a\in(0,1)$ such that
		\[
		\lim_{|n|\to\infty}
		\frac{\alpha_{\lfloor a|n|\rfloor}^{(\varepsilon_0)}
			(\vartheta^n\varpi)}
		{\varepsilon_0(\vartheta^n\varpi)}
		=0
		\]
		for $\mathbb{P}$-a.e. $\varpi\in\mathscr{Q}$.
	\end{definition}
	\begin{definition}
		Let $k\in\mathbb{N}_{+}$ and fix an expansivity
		characteristic $\varepsilon_0$.
		An RDS $\varphi$ is said to satisfy
		$k$-specification if for each constant $c>0$
		there exists a measurable function
		$L_c:\mathscr{Q}\to\mathbb{N}_{+}$
		with the following property.
		
		For $\mathbb{P}$-a.e. $\varpi\in\mathscr{Q}$,
		for any points
		$x_0,x_1,\ldots,x_k\in\mathscr{E}_\varpi$
		and any times
		\[
		-\infty\leqslant n_0<m_1<n_1<\cdots
		<m_k<n_k<m_{k+1}\leqslant+\infty,
		\]
		where all finite times are integers, satisfying $m_{i+1}\geqslant n_i+
		L_c(\vartheta^{n_i}\varpi)$ for each $i\in\{0,1,\ldots,k\}$ for which both
		$n_i$ and $m_{i+1}$ are finite, there exists
		$z\in\mathscr{E}_\varpi$ such that
		\[
		d_{\varepsilon_0;m_i,n_i}^{\varpi}(x_i,z)
		\leqslant c,
		\qquad i=1,\ldots,k,
		\]
		and
		\[
		d(\varphi_\varpi^j x_0,\varphi_\varpi^j z)
		\leqslant c\varepsilon_0(\vartheta^j\varpi)
		\]
		for every $j\in\mathbb{Z}$ with
		$j\leqslant n_0$ or $j\geqslant m_{k+1}$.
		
		The RDS $\varphi$ is said to satisfy
		specification if it satisfies
		$k$-specification for every $k\in\mathbb{N}_{+}$
		with $L_c$ chosen independently of $k$.
	\end{definition}
	\subsection{Random periodic orbit and periodic measure}
	%For the purposes of this subsection, we assume $\mathscr{Q}$ to be a compact metric space. 
	We revisit the definition of a random periodic orbit, as presented in \cite{huang19,HLZ}.
	Whenever we use Definition~\ref{defper}, we assume that $\mathscr Q$ is a compact metric space, $\mathcal B(\mathscr Q)\subseteq\mathcal F$, both $\vartheta$ and $\vartheta^{-1}$ are Borel measurable, and $\varphi$ is jointly Borel measurable. 
	
	\begin{definition}\label{defper}
		Let $L^\infty(\mathscr{Q}, \mathscr{X})$ denote the space of Borel measurable maps from $\mathscr{Q}$ to $\mathscr{X}$ endowed with the  metric $d_{L^\infty(\mathscr{Q}, \mathscr{X})}$ defined as:
		$$d_{L^\infty(\mathscr{Q}, \mathscr{X})}(\psi_1,\psi_2)=\sup_{\oinO}d(\psi_1(\varpi),\psi_2(\varpi)),\ \forall \psi_1,\psi_2\in L^\infty(\mathscr{Q}, \mathscr{X}).$$
		The collection
		$\{\operatorname{graph}(\psi_i)\}_{i=1}^{n}$,
		where $\psi_i\in L^\infty(\mathscr{Q},\mathscr{X})$,
		is called a random periodic orbit of $\Phi$
		with period $n$ if
		\(
		\Phi(\operatorname{graph}(\psi_i))
		=\operatorname{graph}(\psi_{i+1}),
		\, i=1,\ldots,n,
		\)
		where $\psi_{n+1}=\psi_1$. Equivalently, $\varphi_\varpi(\psi_i(\varpi))
		=\psi_{i+1}(\vartheta\varpi)$ with $i=1,\ldots,n$ for every $\varpi\in\mathscr{Q}$. Each $\operatorname{graph}(\psi_i)$ is called
		a random periodic point of $\Phi$.
		For simplicity, we also refer to $\psi_i$
		as a random periodic point. We use $L^\infty(\mathscr Q,\mathscr X)$ here to denote the space of Borel sections equipped with the supremum metric, with equality understood pointwise. For any such section $\psi$, the map
		\[
		(\widetilde\varphi\psi)(\varpi)=\varphi_{\vartheta^{-1}\varpi}\big(\psi(\vartheta^{-1}\varpi)\big)
		\]
		is Borel measurable. Since $\vartheta$ is bijective, $\Phi(\operatorname{graph}\psi)=\operatorname{graph}(\widetilde\varphi\psi)$.
		
	\end{definition}
	
	We now introduce the notion of random periodic
	measures. For each
	$\psi\in L^\infty(\mathscr{Q},\mathscr{X})$,
	define a probability measure $\mu_\psi\in\MPOX$ by
	\[
	\mu_\psi(A)
	=\mathbb{P}\{\varpi\in\mathscr{Q}:
	(\varpi,\psi(\varpi))\in A\},
	\]
	for every $A\in\mathscr{F}\otimes\mathscr{B}$.
	
	Let $\{\operatorname{graph}(\psi_i)\}_{i=1}^{n}$
	be a random periodic orbit of $\Phi$ with period $n$.
	Since $\vartheta$ preserves $\mathbb{P}$, we have $\Phi_*\mu_{\psi_i}=\mu_{\psi_{i+1}}$ for $i=1,\ldots,n,$
	where $\psi_{n+1}=\psi_1$.
	Consequently, the measure $\mu=\frac{1}{n}\sum_{i=1}^{n}\mu_{\psi_i}$ is $\Phi$-invariant. Indeed,
	\[
	\Phi_*\mu
	=\frac{1}{n}\sum_{i=1}^{n}\Phi_*\mu_{\psi_i}
	=\frac{1}{n}\sum_{i=1}^{n}\mu_{\psi_{i+1}}
	=\mu.
	\]
	Such a measure $\mu\in\MP$ is called a
	random periodic measure.
	We denote by $\MpP$ the collection of all
	random periodic measures.

	\section{Maximizing Measures and Maximum Ergodic Averages}\label{sec:maximingmeasures}
	In this section, we begin by introducing the concepts of maximizing measures and maximum ergodic averages. We then establish the equivalence among different maximum ergodic averages when the random function $\psi$ is continuous. To achieve this, we first verify the measurability of the fiber-wise average of specific functions and address the lack of continuity assumptions in the random continuous function with respect to $\varpi$. Our main result in this section is Proposition \ref{LU-alpha=beta=gamma=delta}, that is, the largest time average corresponds to the largest space average.

	For each $\psi\in\mathbf L(\mathscr Q,C(\mathscr X))$, we choose a representative continuous on every fiber by setting it equal to zero on the exceptional fibers. If two such representatives agree outside $N\times\mathscr X$, where $\mathbb P(N)=0$, their orbit sums agree for all $x$ and all times whenever $\varpi\notin\bigcup\limits_{j\in\mathbb Z}\vartheta^{-j}N$.
	Let $\mathcal S_n(\psi)=\sum\limits_{j=0}^{n-1}\psi\circ\Phi^j,$ 
	$A_n=\frac{1}{n}\mathcal S_n(\psi),$
	and $R= \left\{ x \in \mathscr{X} : \lim\limits_{n \to \infty} A_n \text{ exists} \right\}.$ 
	Write $\operatorname{Reg}(\psi,\Phi,\varpi)=R_\varpi$ and adopt the convention $\sup\varnothing=-\infty$, define
	\begin{align*}
		\beta_\varpi(\psi)
		&:=\sup_{x\in\Reg(\psi,\Phi,\varpi)}
		\lim_{n\to\infty}A_n(\varpi,x),\\
		\gamma_\varpi(\psi)
		&:=\sup_{x\in\mathscr X} \limsup\limits_{n\to\infty} A_n(\varpi,x),\\
		\delta_\varpi(\psi)
		&:=\limsup_{n\to\infty}\max_{x\in\mathscr X} A_n(\varpi,x).
	\end{align*}
	
	\begin{lemma}\label{lem1}
		For every $\psi\in\LE$, the functions
		$\beta_\varpi(\psi)$, $\gamma_\varpi(\psi)$ and $\delta_\varpi(\psi)$
		are measurable,
		finite almost everywhere and integrable.
	\end{lemma}
	\begin{proof}
		
		Since each $A_n$ is jointly measurable and continuous in $x$. Thus the set
		\[
		R=\bigl\{(\varpi,x):-\infty<\liminf_{n\to\infty}A_n(\varpi,x)                     =\limsup\limits_{n\to\infty} A_n<\infty\bigr\}
		\]
		is measurable, and $R_\varpi=\Reg(\psi,\Phi,\varpi)$.
		Let $\pi$ denote projection onto $\mathscr Q$. Since $\mathscr X$ is Polish, by the measurable projection
		theorem \cite[Theorem~2.12]{Crauel2002}, for every $a\in\mathbb R$,
		we have that $\{\varpi:\beta_\varpi(\psi)>a\}=\pi(R\cap\{\limsup\limits_{n\to\infty} A_n>a\})\in\mathscr F,$ $\{\varpi:\gamma_\varpi(\psi)>a\}=\pi(\{\limsup\limits_{n\to\infty} A_n>a\})\in\mathscr F.$ For a fixed countable dense
		set $D\subset\mathscr X$, we have that
		$\max\limits_{x\in\mathscr X} A_n(\varpi,x)=\sup\limits_{x\in D} A_n(\varpi,x)$.
		Hence $\delta_\varpi(\psi)$ is measurable.
		
		Fix $x_0\in\mathscr X$ and set
		$\eta=\mathbb P\otimes\delta_{x_0}$. The measures
		$\lambda_n=n^{-1}\sum\limits_{j=0}^{n-1}(\Phi^j)_*\eta$ have marginal $\mathbb P$.
		For $h\in\LE$, we have $h\circ\Phi\in\LE$ and $ \left|\int(h\circ\Phi-h)\,d\lambda_n\right|
		=\frac1n\left|\int(h\circ\Phi^n-h)\,d\eta\right|
		\leqslant\frac{2\|h\|_{\mathbb P}}{n}.$
		Since \(\mathcal{M}_{\mathbb P}(\mathscr Q\times\mathscr X)\) is compact in the narrow topology (see Section 2.1), the sequence \(\{\lambda_n\}_{n\geqslant 1}\) admits an accumulation point $ \lambda\in\MP$.
		Thus $\int|\psi|\,d\lambda\leqslant\|\psi\|_{\mathbb P}<\infty$.
		According to
		Birkhoff's theorem, we have that $\lambda(R)=1$.
		Therefore,
		$1=\int_{\mathscr Q}\lambda_\varpi(R_\varpi)\,d\mathbb P(\varpi),$ so $\lambda_\varpi(R_\varpi)=1$ for $\mathbb P$-a.e.$\varpi.$
		
		Set $g(\varpi)=\|\psi_\varpi\|_\infty$ and let $\mathscr I_\vartheta$
		be the $\vartheta$ invariant $\sigma$-algebra.
		Since \(\psi\in\mathbf L(\mathscr Q,\mathbf C(\mathscr X))\), it follows that
		$ \int_{\mathscr Q}g(\varpi)\,d\mathbb P(\varpi) =\|\psi\|_{\mathbb P}<\infty.$
		Thus, $g\in L^1(\mathbb P)$.
		By Birkhoff's theorem for $(\vartheta,\mathbb P)$, for $\mathbb P$-a.e.$\varpi$,
		\[
		\sup_{x\in\mathscr X}|A_n(\varpi,x)|
		\leqslant\frac1n\sum_{j=0}^{n-1}g(\vartheta^j\varpi)
		\rightarrow G(\varpi)
		:=\mathbb E_{\mathbb P}(g\mid\mathscr I_\vartheta)(\varpi).
		\]
		Thus every limit on $R_\varpi$ lies in $[-G(\varpi),G(\varpi)]$ and
		$\delta_\varpi(\psi)\leqslant G(\varpi)$ a.s..
		Since $R_\varpi\ne\varnothing$ a.s., we obtain
		\[
		-G(\varpi)\leqslant\beta_\varpi(\psi)\leqslant\gamma_\varpi(\psi)
		\leqslant\delta_\varpi(\psi)\leqslant G(\varpi)
		\quad\text{for $\mathbb P$-a.e. }\varpi .
		\]
	\end{proof}

	For every $\psi\in\LE$, let
	\begin{align*}
		\alpha(\psi)& :=\sup_{\mu\in\MP}\int_{\OX} \psi\, d\mu,\\
		\beta(\psi) & := \int_\mathscr{Q} \beta_\varpi(\psi) \, \mathrm{d} \mathbb{P}, \\
		\gamma(\psi) & := \int_\mathscr{Q} \gamma_\varpi(\psi) \, \mathrm{d} \mathbb{P}, \\
		\delta(\psi) & := \int_\mathscr{Q} \delta_\varpi(\psi) \, \mathrm{d} \mathbb{P}.
	\end{align*}
	
	\begin{proposition}\label{LU-alpha=beta=gamma=delta}
		For every $\psi\in\LE$,
		\[
		\alpha(\psi)=\beta(\psi)=\gamma(\psi)=\delta(\psi).
		\]
	\end{proposition}
	\begin{proof}
		Choose $\psi\in\LE$ as in
		Lemma~\ref{lem1}, and write $S_n=\mathcal S_n(\psi)$.
		Fix $\mu\in\MP$, we have that
		$\int|\psi|\,d\mu\leqslant\|\psi\|_{\mathbb P}<\infty$.
		By Birkhoff's pointwise ergodic theorem,
		\[
		\frac{S_n(\varpi,x)}{n}\longrightarrow
		u(\varpi,x):=\mathbb E_\mu(\psi\mid\mathscr I_\Phi)(\varpi,x)
		\quad\text{for $\mu$-a.e. }(\varpi,x),
		\]
		where $\mathscr I_\Phi$ is the $\Phi$-invariant $\sigma$-algebra.
		Since $u\in L^1(\mu)$, the above limit exists for \(\mu\)-a.e. \((\varpi,x)\). Hence, by the definition of \(\operatorname{Reg}(\psi,\Phi,\varpi)\), we have
		$x\in\operatorname{Reg}(\psi,\Phi,\varpi)$
		for \(\mu\)-a.e. \((\varpi,x)\). Consequently, \(u(\varpi,x)\leqslant\beta_\varpi(\psi)\) for \(\mu\)-a.e. \((\varpi,x)\). By Lemma~\ref{lem1}, we obtain
		$\int\psi\,d\mu=\int u\,d\mu
		\leqslant\int_{\mathscr Q}\beta_\varpi(\psi)\,d\mathbb P(\varpi)
		=\beta(\psi).$
		Taking the supremum over $\mu\in\MP$, we have that $\alpha(\psi)\leqslant\beta(\psi)$.
		Since $\beta(\psi)\leqslant\gamma(\psi)\leqslant\delta(\psi)$ by definition,
		it remains to prove $\delta(\psi)\leqslant\alpha(\psi)$.
		
		Set $a_n(\varpi)=\max\limits_{x\in\mathscr X}S_n(\varpi,x)$ and
		$g(\varpi)=\|\psi_\varpi\|_\infty$.
		As in Lemma~\ref{lem1}, taking the supremum over a countable dense
		subset, one can get that $a_n$ is measurable.
		As $S_{n+m}=S_n+S_m\circ\Phi^n$, we have that
		$a_{n+m}\leqslant a_n+a_m\circ\vartheta^n,$
		$|a_n|\leqslant\sum\limits_{j=0}^{n-1}g\circ\vartheta^j .$
		Since \(g\in L^1(\mathbb P)\), we have
		$\|a_n\|_1
		\leqslant\sum\limits_{j=0}^{n-1}\int_{\mathscr Q}
		g\circ\vartheta^j\,d\mathbb P =n\|g\|_1<\infty.$
		According to Kingman's subadditive ergodic theorem, $a_n/n$ converges to $\delta_\varpi(\psi)$
		for $\mathbb P$-a.e. $\varpi$. 
		For $E\in\mathscr F$ and $R>0$, we have that
		\[
		\int_E\frac{|a_n|}{n}\,d\mathbb P
		\leqslant\frac1n\sum_{j=0}^{n-1}\int_E g\circ\vartheta^j\,d\mathbb P
		\leqslant R\,\mathbb P(E)+\int_{\{g>R\}}g\,d\mathbb P .
		\]
		Thus $(a_n/n)_{n\geqslant1}$ is uniformly integrable. By Vitali's theorem
		the convergence also holds in $L^1(\mathbb P)$, so
		\(  \delta(\psi)=\lim\limits_{n\to\infty}\frac1n\int_{\mathscr Q}a_n\,d\mathbb P .
		\)
		
		Fix a dense sequence $(q_k)_{k\geqslant1}$
		in $\mathscr X$.
		For each $n\geqslant1$, define $k_n(\varpi)
		:=\min\left\{k\geqslant1:
		S_n(\varpi,q_k)>a_n(\varpi)-1\right\}$ and set $x_n(\varpi)=q_{k_n(\varpi)}$.
		By the continuity of $S_n(\varpi,\cdot)$
		and the density of $(q_k)_{k\geqslant1}$,
		the set over which the minimum is taken is nonempty.
		Thus $k_n$ is well defined.
		Moreover, for every $\ell\geqslant1$,
		\[
		\{\varpi:k_n(\varpi)\leqslant\ell\}
		=
		\bigcup_{k=1}^{\ell}
		\{\varpi:S_n(\varpi,q_k)>a_n(\varpi)-1\}
		\in\mathscr F.
		\]
		Hence both $k_n$ and $x_n$ are measurable.

		Writing $T_*$ for pushforward by $T$, define
		\(
		\lambda_n=(\mathrm{id}_{\mathscr Q},x_n)_*\mathbb P,\)
		\(\mu_n=\frac1n\sum\limits_{j=0}^{n-1}(\Phi^j)_*\lambda_n .\)
		Each summand has marginal $(\vartheta^j)_*\mathbb P=\mathbb P$.
		By compactness of $\MPOX$, the sequence $(\mu_n)$ has a narrow
		accumulation point $\mu$ in this space.
		For every $h\in\LE$, we have $h\circ\Phi\in\LE$. It follows from the definition of \(\mu_n\) that
		\[
		\left|\int(h\circ\Phi-h)\,d\mu_n\right|
		=\frac1n\left|\int(h\circ\Phi^n-h)\,d\lambda_n\right|
		\leqslant\frac{2\|h\|_{\mathbb P}}{n}.
		\]
		Thus $\int h\circ\Phi\,d\mu=\int h\,d\mu$ for all such $h$, and $\mu\in\MP$. Moreover, 
		\[
		\frac1n\int a_n\,d\mathbb P-\frac1n
		\leqslant\int\psi\,d\mu_n
		=\frac1n\int S_n(\varpi,x_n(\varpi))\,d\mathbb P(\varpi)
		\leqslant\frac1n\int a_n\,d\mathbb P .
		\]
		Since $n^{-1}\int a_n\,d\mathbb P\to\delta(\psi)$, the two preceding inequalities give $\int\psi\,d\mu_n\to\delta(\psi)$. Thus
		\begin{equation}\label{deltaleqalpha}
			\delta(\psi)=\lim_{n\to\infty}\int\psi\,d\mu_n
			=\int\psi\,d\mu\leqslant\alpha(\psi).
		\end{equation}
		In particular, for every $\psi\in\mathbf L(\mathscr Q,C(\mathscr X))$,
		\[
		\lim_{n\to\infty}\int_\mathscr Q\max_{x\in\mathscr X} A_n(\varpi,x)\,d\mathbb P(\varpi)=\alpha(\psi).
		\]

	\end{proof}

	\begin{definition}
		Given $\psi\in\LE$, we introduce the notion of maximum ergodic average for $\psi$ as: 
		\(
		\alpha(\psi) = \sup\limits_{\mu \in \MP} \int_{\OX} \psi \, d\mu.
		\)
		A measure $\mu \in \MP$ is said to be $\psi$-maximizing if  $\int_{\OX} \psi \, d\mu = \alpha(\psi)$. The collection of all such $\psi$-maximizing measures is denoted by $\mathcal{M}_{\max}(\psi)$.
	\end{definition}
	
	\begin{proposition}\label{pro3.6}
		Let $\psi\in\LE$. Then the following statements hold.
		\begin{itemize}
			\item[(i)]
			There exists at least one $\psi$-maximizing measure.
			
			\item[(ii)]
			The set $\mathcal M_{\max}(\psi)$ is a compact
			metrizable face of $\MP$.
			
			\item[(iii)]
			If $\vartheta$ is ergodic with respect to $\mathbb P$,
			then $\MP$ is a compact metrizable Choquet simplex
			whose extreme points are precisely the ergodic
			measures in $\MP$.
			Moreover, every extreme point of
			$\mathcal M_{\max}(\psi)$ is ergodic.
			In particular, there exists at least one ergodic
			$\psi$-maximizing measure.
		\end{itemize}
	\end{proposition}
	
	\begin{proof}
		(i) Since $\MP$ is compact and $\nu\mapsto\nu(\psi)$ is continuous in the narrow topology, thus $\mathcal{M}_{\max}(\psi)\ne\varnothing$. There is $\mu\in\MP$ such that 
		$  \alpha(\psi)\leqslant\delta(\psi) \leqslant\int_{\OX}\psi\, d\mu \leqslant \alpha(\psi),
		$
		which shows 
		$\int_{\OX}\psi\, d\mu = \alpha(\psi).$
		
		(ii) Since the functional
		$\mu\mapsto\int\psi\,d\mu$
		is continuous and affine on $\MP$,
		the set
		\[
		\mathcal M_{\max}(\psi)
		=\left\{\mu\in\MP:
		\int\psi\,d\mu=\alpha(\psi)\right\}
		\]
		is a closed convex subset of $\MP$.
		Hence it is compact and metrizable. To show that $\mathcal M_{\max}(\psi)$ is a face of
		$\MP$, suppose that $\mu=t\mu_1+(1-t)\mu_2
		\in\mathcal M_{\max}(\psi),$
		where $\mu_1,\mu_2\in\MP$ and $t\in(0,1)$.
		Then
		\[
		\begin{aligned}
			\alpha(\psi)
			=\int\psi\,d\mu&=t\int\psi\,d\mu_1
			+(1-t)\int\psi\,d\mu_2\\
			&\leqslant t\alpha(\psi)+(1-t)\alpha(\psi)
			=\alpha(\psi).
		\end{aligned}
		\]
		It follows that $\int\psi\,d\mu_1
		=\int\psi\,d\mu_2
		=\alpha(\psi).$
		Thus $\mu_1,\mu_2\in\mathcal M_{\max}(\psi)$,
		which proves that $\mathcal M_{\max}(\psi)$
		is a face of $\MP$.
		
		(iii)Let $\mathscr B_{\mathscr Q}$ denote the Borel $\sigma$-algebra
		of the base, and write
		$f(\varpi)=\varphi_\varpi$.
		Choose Borel measurable maps $T,S\colon\mathscr Q\to\mathscr Q$
		and $F\colon\mathscr Q\to C(\mathscr X,\mathscr X)$ such that
		\(
		T(\varpi)=\vartheta\varpi,\,
		S(\varpi)=\vartheta^{-1}\varpi,\,
		F(\varpi)=\varphi_\varpi
		\,\text{for $\mathbb P$-a.e. $\varpi\in\mathscr Q$}.
		\)
		Choose $N_0\in\mathscr B_{\mathscr Q}$ with $\mathbb P(N_0)=0$
		such that
		\(\{T\neq\vartheta\}\cup\{S\neq\vartheta^{-1}\}
		\cup\{F\neq f\}\subseteq N_0.
		\)
		Let $\mathcal G$ be the countable family of all finite compositions
		of $T$ and $S$, including the identity, and set
		\(\mathscr Q_0
		:=\mathscr Q\setminus\bigcup\limits_{g\in\mathcal G}g^{-1}(N_0).
		\)
		Since $T$ and $S$ preserve $\mathbb P$, we have
		$\mathbb P(\mathscr Q_0)=1$. By construction,
		\(T(\mathscr Q_0)=S(\mathscr Q_0)=\mathscr Q_0,
		\,
		T\circ S=S\circ T=\mathrm{id}
		\,\text{on }\mathscr Q_0.
		\)
		Moreover, $(T,S,F)=(\vartheta,\vartheta^{-1},f)$ on $\mathscr Q_0$.
		
		Since $\mathscr F$ is the $\mathbb P$-completion of
		$\mathscr B_{\mathscr Q}$, for every
		$E\in\mathscr F\otimes\mathcal B(\mathscr X)$ there exist
		$B_E\in\mathscr B_{\mathscr Q}\otimes\mathcal B(\mathscr X)$
		and $N_E\in\mathscr B_{\mathscr Q}$ such that
		\( E\triangle B_E\subseteq N_E\times\mathscr X,
		\, \mathbb P(N_E)=0.
		\)
		Thus, for every Borel probability measure $\nu$ with
		$\pi_*\nu=\mathbb P$ extends uniquely to
		$\mathscr F\otimes\mathcal B(\mathscr X)$ via
		\(
		\bar\nu(E):=\nu(B_E).
		\)  
		
		Let $\mu\in\mathcal M_{\mathbb P}(\Phi)$ and write $\mu=\int\nu\,d\tau_\mu(\nu)$ for its ergodic decomposition \cite[Theorem~3.8.4]{Hochman2013}. The measures $\pi_*\nu$ are $\vartheta$-invariant and satisfy
		\(
		\int \pi_*\nu\,d\tau_\mu(\nu)=\mathbb P.
		\) Since $\mathbb P$ is ergodic, we have that $\pi_*\nu=\mathbb P$ for $\tau_\mu$-a.e. $\nu$. Let $\mathcal A$ be a countable algebra generating
		$\mathcal B(\mathscr Q)$. For $A\in\mathcal A$, set
		\(
		B:=\{\nu:(\pi_*\nu)(A)>\mathbb P(A)\},
		\, p:=\tau_\mu(B).
		\)
		If $\nu\mapsto(\pi_*\nu)(A)$ is not $\tau_\mu$-a.s.constant,
		then $0<p<1$, since
		\(
		\int (\pi_*\nu)(A)\,d\tau_\mu(\nu)=\mathbb P(A).
		\)
		Define
		\(
		\eta_1:=\frac{1}{p}\int_B\pi_*\nu\,d\tau_\mu(\nu),
		\,
		\eta_2:=\frac{1}{1-p}\int_{B^c}\pi_*\nu\,d\tau_\mu(\nu).
		\)
		Then $\eta_1$ and $\eta_2$ are $\vartheta$-invariant and
		satisfying
		\(
		\mathbb P=p\eta_1+(1-p)\eta_2,
		\,
		\eta_1(A)>\mathbb P(A)>\eta_2(A),\)
		contradicting the extremality of $\mathbb P$.
		Since $\mathcal A$ is countable and generates
		$\mathcal B(\mathscr Q)$, it follows that
		$\pi_*\nu=\mathbb P$ for $\tau_\mu$-a.e. $\nu$.
		
		Let $K=\mathcal M_{\mathbb P}(\Phi)$ and let $(h_j)_{j\geqslant1}$
		be a countable dense subset of $\mathbf L(\mathscr Q,C(\mathscr X))$.
		The Borel $\sigma$-algebra of the narrow topology on $K$ is generated
		by the maps $\nu\mapsto\nu(h_j)$, $j\geqslant 1$.
		By a monotone class argument starting with functions of the form
		$\mathbf 1_A(\varpi)u(x)$, where $A\in\mathscr F$ and
		$u\in C(\mathscr X)$, this $\sigma$-algebra coincides with the
		evaluation $\sigma$-algebra. Hence the uniqueness of the ergodic
		decomposition on the standard Borel model carries over to $K$.
		Every ergodic measure in $K$ is an extreme point of $K$.
		Conversely, every extreme point of $K$ has a trivial ergodic
		decomposition and is therefore ergodic. Since $K$ is compact
		and metrizable, the existence and uniqueness of the ergodic
		decomposition imply that $K$ is a Choquet simplex with
		$\operatorname{ext}(K)=\mathcal M_{\mathbb P}^{e}(\Phi)$.
		
		By~(ii), $\mathcal M_{\max}(\psi)$ is a nonempty compact face of $K$.
		By the Krein--Milman theorem, it has an extreme point, which is
		also extreme in $K$ and hence ergodic. Thus $\psi$ admits an
		ergodic maximizing measure.

	\end{proof}

	\section{Generic uniqueness}\label{sec:genericuniqueness}
	
	By Proposition \ref{pro3.6}, the existence of a $\psi$-maximizing measure is always guaranteed for any $\psi\in\LE$. However, uniqueness fails in general unless the space of invariant measures $\mathcal{M}_{\mathbb{P}}(\Phi)$ is a singleton. 
	
	In this section, we establish that for a natural
	class of function spaces $G$, the set
	\[
	\mathcal{O}(G)
	=\{\psi\in G:\text{there exists a unique }
	\psi\text{-maximizing measure}\}
	\]
	is a countable intersection of open and dense
	subsets of $G$.
	In particular, if $G$ is a Baire space, then
	$\mathcal{O}(G)$ is a dense $G_\delta$ subset of $G$.
	Thus, uniqueness of maximizing measures is a
	generic property in $G$.

	%This highlights the structural robustness of uniqueness within this function class under the given assumptions.
	Let $G$ be a topological space.
	A countable intersection of open subsets of $G$
	is called a $G_\delta$ set.
	A subset of $G$ is said to be residual if it contains
	a countable intersection of open and dense subsets of $G$.
	A property is said to be generic if it holds on a
	residual subset of $G$.
	The space $G$ is called a Baire space if every
	countable intersection of open and dense subsets of $G$
	is dense in $G$.
	By the Baire category theorem \cite[p.~158]{MR1013117},
	every complete metric space, and hence every Banach
	space, is a Baire space.
	
	%Theorem \ref{4.2} establishes general conditions that ensure the genericity of having a unique maximizing measure. 
	
	The following theorem provides general conditions under which maximizing measures are generically unique. Specifically, no additional hypotheses are imposed on the RDS $\varphi$.
	
	\begin{theorem} \label{4.2}  Assume that  $G$ is a topological vector space densely and continuously embedded in $\LE$. Then $\mathcal{O}(G)$ is a countable intersection of open and dense subsets of $G$.
		
		If $G$ is a Baire space, then $\mathcal{O}(G)$ is dense in $G$.
	\end{theorem} 
	To prove Theorem \ref{4.2} we first introduce auxiliary notation and establish a preliminary lemma.
	
	\begin{definition}
		Let $\psi, h \in \LE$, define
		\begin{equation}\label{equation13}
			\alpha(h \mid \psi)=\max _{\mu \in \mathcal{M}_{\max }(\psi)} \int_{\OX} h d \mu 
		\end{equation}
		the relative maximum ergodic average of $h$ given $\psi$. Define
		\begin{equation}\label{equation14}
			\mathcal{M}_{\max }(h \mid \psi)=\left\{\mu \in \mathcal{M}_{\max }(\psi): \int_{\OX} h d \mu=\alpha(h \mid \psi)\right\}. 
		\end{equation}
		
	\end{definition}
	
	The Hausdorff distance $d_H$ between two nonempty
	compact subsets $\mathcal A$ and $\mathcal B$
	of $\mathbb R$ is defined by
	\[
	d_H(\mathcal A,\mathcal B)
	:=\max\left\{
	\max_{a\in\mathcal A}\min_{b\in\mathcal B}|a-b|,
	\max_{b\in\mathcal B}\min_{a\in\mathcal A}|a-b|
	\right\}.
	\]
	
	\begin{lemma}\label{4.4}
		Assume $\psi, h \in \LE$. Then
		\begin{equation}\label{equation15}
			\left\{
			\int_{\OX}h\,d\mu:
			\mu\in\mathcal M_{\max}(\psi+\varepsilon h)
			\right\}
			\xrightarrow{d_H}
			\{\alpha(h\mid\psi)\}
			\quad\text{as }\varepsilon\to0^+.
		\end{equation}
	\end{lemma} 
	\begin{proof}
		Choose a sequence \((\varepsilon_i)_{i\geqslant 1}\) of positive real numbers such that \(\varepsilon_i\to 0\) as \(i\to\infty\) and choose $m_{\varepsilon_i}\in\mathcal M_{\max}(\psi+\varepsilon_i h)$. By compactness and metrizability we may pass to a subsequence for which $m_{\varepsilon_i}\to m$ in the narrow topology. For every $\mu\in\mathcal M_{\mathbb P}(\Phi)$,
		\begin{equation}
			\int(\psi+\varepsilon_i h)\,dm_{\varepsilon_i}
			\geqslant \int(\psi+\varepsilon_i h)\,d\mu . \tag{4.4}
		\end{equation}
		Since $|\int h\,dm_{\varepsilon_i}|\le\|h\|_{\mathbb P}$, passage to the limit gives $m\in\mathcal M_{\max}(\psi)$. For $\mu\in\mathcal M_{\max}(\psi)$ we also have
		\begin{equation}
			\int\psi\,d\mu\geqslant\int\psi\,dm_{\varepsilon_i}. \tag{4.5}
		\end{equation}
		Combining (4.4) and (4.5) and dividing by $\varepsilon_i>0$ yields $\int h\,dm_{\varepsilon_i}\geqslant\int h\,d\mu$. Hence $m\in\mathcal M_{\max}(h\mid\psi)$ and $\int h\,dm=\alpha(h\mid\psi)$.
		
		If (4.3) failed, there would be a sequence $\varepsilon_i\downarrow0$ and a choice of $m_{\varepsilon_i}$ for which $|\int h\,dm_{\varepsilon_i}-\alpha(h\mid\psi)|$ stayed bounded away from zero. The preceding argument gives a convergent subsequence of these integrals with limit $\alpha(h\mid\psi)$, a contradiction.
		
	\end{proof}
	
	\begin{proof}[Proof of Theorem \ref{4.2}.] 
		As noted in Section~2.1, $\mathbf L(\mathscr Q,C(\mathscr X))$ is separable. Since $G$ is dense, we may choose a sequence $(h_i)_{i\geqslant1}$ in $G$ that is dense in $\mathbf L(\mathscr Q,C(\mathscr X))$.  Since \(\|\nu(h)|\leqslant\|h\|_{\mathbb P}\) for every \(\nu\in\mathcal M_{\mathbb P}(\Phi)\), any two measures in this space that agree on the dense sequence also agree on all of \(\mathbf L(\mathscr Q,C(\mathscr X))\). Hence the two measures coincide.
		
		Since the $\sigma$-algebra on $\mathscr{Q}$ is countably generated, $\LE$ is separable. As $G$ is dense in $\LE$, there exists a countable subset of $G$ that is dense in $\LE$. Precisely, let $\left\{\psi_{n}: n \in \mathbb{N}\right\}$ be a dense subset of $\LE$.  For each $n$, we can choose $e_{n, i} \in G$ such that $e_{n, i} \rightarrow \psi_{n}$ as $i\rightarrow\infty$. This implies that the family $\left\{e_{n, i}:(n, i) \in \mathbb{N}^{2}\right\}$ is dense in $\LE$. We write $\left\{h_{i}\right\}_{i=1}^{\infty}$ to denote this countable subset of $G$. By \cite[Lemma 1.2.6]{Bog93}, any measure $\mu$ is uniquely determined by its integration against the sequence $\left\{h_{i}\right\}_{i=1}^{\infty}$. Therefore, $\mathcal{M}_{\max }(\psi)$ is a singleton if and only if the closed interval
		$
		M_{i}(\psi):=\left\{\int_{\OX} h_{i} d \mu: \mu \in \mathcal{M}_{\max }(\psi)\right\}
		$
		is a singleton for all $i \geqslant 1$.
		
		If we set
		$
		G_{i, k}:=\left\{\psi \in G:\left|M_{i}(\psi)\right| \geqslant k^{-1}\right\},$
		where $|\cdot|$ denotes length, then the complement $\mathcal{O}(G)^{c}$ can be written as
		$$
		\begin{aligned}
			\mathcal{O}(G)^{c} & =\left\{\psi \in G: \mathcal{M}_{\max }(\psi) \text { is not a singleton }\right\} \\
			& =\left\{\psi \in G:\left|M_{i}(\psi)\right|>0 \text { for some } i \in \mathbb{N}\right\} \\
			& =\bigcup_{k=1}^{\infty}\left\{\psi \in G:\left|M_{i}(\psi)\right| \geqslant k^{-1}, \text { for some } i \in \mathbb{N}\right\} \\
			& =\bigcup_{k=1}^{\infty} \bigcup_{i=1}^{\infty}\left\{\psi \in G:\left|M_{i}(\psi)\right| \geqslant k^{-1}\right\} \\
			& =\bigcup_{k=1}^{\infty} \bigcup_{i=1}^{\infty} G_{i, k}.
		\end{aligned}
		$$
		We assert that each $G_{i, k}$ is closed with empty interior. Consequently, this implies that
		$$
		\mathcal{O}(G)=\left\{\psi \in G: \mathcal{M}_{\max }(\psi) \text { is a singleton }\right\}=\bigcap_{k=1}^{\infty} \bigcap_{i=1}^{\infty} G_{i, k}^{c}
		$$
		is a countable intersection of open dense subsets of $G$.
		
		To demonstrate that $G_{i, k}$ is a closed subset of $G$, consider a net $\left\{\psi_{\alpha}\right\}$ in $G_{i, k}$ such that $\psi_{\alpha} \rightarrow \psi$ in $G$. We can express $M_{i}\left(\psi_{\alpha}\right)=\left[\int_{\OX} h_{i} d \mu_{\alpha}^{-}, \int_{\OX} h_{i} d \mu_{\alpha}^{+}\right]$ for measures $\mu_{\alpha}^{ \pm} \in \mathcal{M}_{\max }\left(\psi_{\alpha}\right) \subset \MP$. Since $\mathcal M_{\mathbb P}(\Phi)\times\mathcal M_{\mathbb P}(\Phi)$ is compact, the net of pairs $(\mu_\alpha^-,\mu_\alpha^+)$ has a subnet such that
		\begin{equation}
			(\mu_\alpha^-,\mu_\alpha^+)\rightarrow(\mu^-,\mu^+)
			\quad\text{in the product of the narrow topologies}. \tag{4.4}
		\end{equation}
		Along this subnet, $\mu^+(h_i)-\mu^-(h_i)\geqslant1/k$. Moreover,
		\[
		|\mu_\alpha^\pm(\psi_\alpha)-\mu^\pm(\psi)|
		\leqslant\|\psi_\alpha-\psi\|_{\mathbb P}
		+|\mu_\alpha^\pm(\psi)-\mu^\pm(\psi)|\rightarrow0.
		\]
		For each $m\in\mathcal M_{\mathbb P}(\Phi)$, we have $\mu_\alpha^\pm(\psi_\alpha)\geqslant m(\psi_\alpha)\to m(\psi)$. Thus both limits belong to $\mathcal M_{\max}(\psi)$, and $|M_i(\psi)|\geqslant1/k$. Thus $G_{i,k}$ is closed.
		
		Since $G$ is continuously embedded in $\LE$, we have $\psi_{\alpha} \rightarrow \psi$ in $\LE$. Consequently, $$\int_{\OX} \psi_{\alpha} d \mu_{\alpha}^{-}=\int_{\OX}\left(\psi_{\alpha}-\psi\right) d \mu_{\alpha}^{-}+\int_{\OX} \psi d \mu_{\alpha}^{-} \rightarrow \int_{\OX} \psi d \mu^{-}$$ and for every $m \in \MP$, $$\int_{\OX} \psi_{\alpha} d m \rightarrow \int_{\OX} \psi d m.$$ Since $\int_{\OX} \psi_{\alpha} d \mu_{\alpha}^{-} \geqslant \int_{\OX} \psi_{\alpha} d m$ for all $m \in \MP$, we deduce that $$\int_{\OX} \psi d \mu^{-} \geqslant \int_{\OX} \psi d m\,\,\mbox{for all}\,\,m \in \MP,$$ which means that $\mu^{-}$ is $\psi$-maximizing.  By the same argument,  $\mu^{+}$ is also $\psi$-maximizing.
		
		If $\psi\in G_{i,k}$, by Lemma~\ref{4.4}, $|M_i(\psi+\varepsilon h_i)|\to0$ as $\varepsilon\downarrow0$. Since $\psi+\varepsilon h_i\to\psi$ in $G$, every neighborhood of $\psi$ meets the complement of $G_{i,k}$. Hence $G_{i,k}$ has empty interior.
		
	\end{proof}
	
	For instance, the following result is a direct consequence of Theorem \ref{4.2}.
	
	\begin{corollary}
		Let $r\in\mathbb Z_{\geqslant 0}$ and $0\leqslant\theta\leqslant 1$.
		Suppose that $\mathscr X$ is a compact metric space if $r=0$
		and a compact smooth manifold with the atlas of Definition~\ref{def2.4},
		if $r\geqslant 1$. Let $\varphi\colon\mathscr Q\times\mathscr X
		\to\mathscr X$ be a continuous RDS.
		Then a generic potential
		$\psi\in\mathbf L(\mathscr Q,C^{r,\theta}(\mathscr X))$
		admits a unique maximizing measure. 
	\end{corollary}

	\section{Every ergodic measure is uniquely maximized}\label{sec:uniquelymaximized}
	
	It is clear that for all invariant measures $\mu \in \MP$, there exists some $\psi\in\LE$ for which $\mu$ is $\psi$-maximizing. Specifically, if $\psi$ is a constant, then every $\mu \in \MP$ is $\psi$-maximizing. However, for $\mu$ to be the unique maximizing measure associated with some $\psi\in\LE$, the situation is more complex. If $\mathcal M_{\max}(\psi)=\{\mu\}$, then $\{\mu\}$ is a face of $\mathcal M_{\mathbb P}(\Phi)$ by Proposition~\ref{pro3.6} (ii). Hence $\mu$ is an extreme point of $\mathcal M_{\mathbb P}(\Phi)$. If $\vartheta$ is ergodic with respect to $\mathbb P$, Proposition~\ref{pro3.6} (iii) implies that $\mu$ is ergodic. We first prove two facts about continuous affine functions on $\mathcal M_{\mathbb P}(\Phi)$. The key theorem of this section is Theorem \ref{them4.9}. In order to prove Theorem \ref{them4.9}, we require Proposition \ref{pro4.7}, Proposition \ref{pro4.8}, along with the notations and definitions given below.
	
	Suppose $E$ is a convex set. 
	For a non-empty collection $G\subset E$, the convex hull of $G$, written $\mbox{co}(G)$, is the minimal
	convex set containing $G$. The closed convex hull of $G$, denoted by $\overline{\mbox{co}}(G)$ is the smallest closed convex set containing $G$, and coincides with the closure of $\mbox{co}(G)$. A non-empty convex collection
	$F\subset E$ is called a face of $E$ if for any $e_1, e_2 \in E$
	and $0<\lambda<1$, the condition $\lambda e_1 + (1-\lambda)e_2\in F$ implies that $e_1, e_2 \in F$. We are particularly interested in closed faces. The simplest example of a closed face is a singleton set $\{k\}$, where $k \in F$ is an extreme point. 
	
	Consider $U$ as a convex collection of a topological vector space. A function $\psi:U\rightarrow \mathbb{R}$ is called affine if it satisfies $$\psi(\xi e_1+(1-\xi)e_2)=\xi \psi(e_1)+(1-\xi)\psi(e_2)$$ for all $e_1,e_2\in U$ and $0\leqslant\xi\leqslant1$. 
	By adapting the proof of \cite[Lemma 4]{MR2226487}, we sketch the proof of Propositions \ref{pro4.7} and \ref{pro4.8}.
	
	\begin{proposition}\label{pro4.7}
		Let $\mathcal{D}$ be a closed face of $\MP$. Then there exists a continuous affine functional $\psi$ : $\MP \rightarrow \mathbb{R}$, continuous with respect to the narrow topology, satisfying $\psi(\mu)=0$ for every $\mu\in\mathcal{D}$ and $\psi(\nu)>0$ for every $\nu \in \MP \backslash \mathcal{D}$.
	\end{proposition}
	\begin{proof}
		Write $K=\mathcal M_{\mathbb P}(\Phi)$. We regard $K$ as a compact convex subset of the dual of $\mathbf L(\mathscr Q,C(\mathscr X))$ with its weak-star topology. If $D=K$, take $\psi=0$. Otherwise fix $\nu_0\in K\setminus D$. By strictly separating \(\nu_0\) from \(D\) and normalizing the resulting continuous affine function to have minimum zero on \(K\), we obtain a nonnegative continuous affine function \(g\) on \(K\) satisfying \(g(\nu_0)>\delta:=\max\limits_{\nu\in D}g(\nu).\)
		
		We first show that, for every $\varepsilon>0$, there is a continuous affine function $h$ on $K$ such that
		\(\max\{0,g-\delta\}-\varepsilon<h<g+\varepsilon\)
		on $K,$ $h<\varepsilon$ on \(D.\)
		In the product of the dual space and $\mathbb R$, consider the two convex sets
		\[
		\begin{aligned}
			&\operatorname{co}\big((K\times\{0\})\cup\{(\mu,g(\mu)-\delta):\mu\in K\}\big),\\
			&\operatorname{co}\big((D\times\{0\})\cup\{(\mu,g(\mu)):\mu\in K\}\big).
		\end{aligned}
		\]
		Each is compact, since its points are convex combinations of one point from each of two compact convex sets. 
		
		We claim that if
		\(
		a\mu+(1-a)\nu=t\eta+(1-t)y,\) 
		\( \mu,\nu,y\in K,\)\( \eta\in D,\)\( 0\leqslant a,t\leqslant1,
		\)
		then $a(g(\mu)-\delta)\leqslant(1-t)g(y)$. This is immediate for $a=0$, so suppose $a>0$.
		Let $m_2=(a\mu-t\eta)^+$ and $m_1=a\mu-m_2$. The measure $m_1$ is the largest measure dominated by both $a\mu$ and $t\eta$, and $0\leqslant m_2\leqslant(1-t)y$. Indeed, $a\mu-t\eta=(1-t)y-(1-a)\nu$, so its positive part is dominated by $(1-t)y$. Since $\Phi_*m_1$ is also dominated by both measures and has the same mass as $m_1$, it equals $m_1$. Thus $m_2$ is invariant as well. Write $\pi_*m_1=b\mathbb P$. Then $0\leqslant b\leqslant a$, and $b\circ\vartheta=b$ almost surely.
		
		The positive measures
		$v=m_1+((a-b)\circ\pi)\,\eta,$ 
		$w=(1-t)y-m_2+((a-b)\circ\pi)\,\eta$
		are invariant and have marginals $a\mathbb P$ and $(1-t)\mathbb P$, respectively. Here multiplication by a function of $\pi$ denotes the measure with that density relative to $\eta$. In particular, $\pi_*m_2=(a-b)\mathbb P$, while $\pi_*(((a-b)\circ\pi)\,\eta)=(a-b)\mathbb P$. The two terms cancel in the marginal of $w$.
		
		% Continuation of the proof of Proposition 5.1.
		%\pagebreak % Omit this page break when inserting the proof in the manuscript.
		Since $v\leqslant(1+a)\eta$, we have $(1+a)\eta-v\in K$. The decomposition
		\(
		\eta=\frac{a}{1+a}\frac va+\frac{1}{1+a}\big((1+a)\eta-v\big)
		\)
		and the face property imply $v/a\in D$. Write $w=(1-t)z$ for some $z\in K$, taking any $z\in K$ if $t=1$. We have $a\mu+(1-t)z=v+(1-t)y$. Dividing by $a+1-t$ and using affinity,
		\[
		a g(\mu)+(1-t)g(z)=a g(v/a)+(1-t)g(y)
		\leqslant a\delta+(1-t)g(y).
		\]
		As $g(z)\geqslant0$, this proves the claim.
		
		Translate the first compact convex set down by $\varepsilon$ and the second up by $\varepsilon$. They are disjoint. Strictly separate them by a hyperplane $\ell(\nu)+cs=r$, with the first set below the hyperplane in the sense that $\ell(\nu)+cs<r$. The points $(\eta,-\varepsilon)$ and $(\eta,\varepsilon)$ in the respective sets show that $c>0$. Put $h=(r-\ell)/c$, the first separation inequality, evaluated at heights $-\varepsilon$ and $g(\nu)-\delta-\varepsilon$, we have that
		$ h(\nu)>\max\{0,g(\nu)-\delta\}-\varepsilon.$
		By the second inequality, $h(\nu)<g(\nu)+\varepsilon$ on $K$ and $h(\nu)<\varepsilon$ on $D$.
		
		Starting with $g_0=g$, choose $\varepsilon_j>0$ for $j\geqslant0$ such that $4\sum\limits_{j\geqslant0}\varepsilon_j<g_0(\nu_0)-\delta$. Apply the construction to $g_j$ and $\delta_j=\max\limits_D g_j$ with $\varepsilon=\varepsilon_j$. For the resulting $h$, put $g_{j+1}=h+\varepsilon_j$. Then
		$ g_{j+1}\geqslant0$, $\delta_{j+1}\leqslant2\varepsilon_j,$ 
		$\|g_{j+1}-g_j\|_\infty\leqslant\delta_j+2\varepsilon_j .$
		Since $\delta_0=\delta$, the sum of these norm differences is at most $\delta+4\sum\limits_{j\geqslant0}\varepsilon_j<g_0(\nu_0)$. Thus $g_j$ converges uniformly to a nonnegative continuous affine function $\psi_{\nu_0}$ which vanishes on $D$ and is positive at $\nu_0$.
		
		The sets $\{\mu\in K:\psi_\nu(\mu)>0\}$, $\nu\in K\setminus D$, cover $K\setminus D$. Since $K$ is compact metrizable, there is a countable subcover indexed by $\nu_1,\nu_2,\ldots$, with repetitions if the subcover is finite. The uniformly convergent series
		\[
		\psi=\sum_{j=1}^\infty
		2^{-j}\frac{\psi_{\nu_j}}{\|\psi_{\nu_j}\|_\infty}
		\]
		defines a continuous affine function with the required zero set and sign.
	\end{proof}

	Let $\mathscr{M}(\mathscr{X})$ be a finite signed space on $\mathscr{X}$, which is the dual of $C(\mathscr{X})$ and let $$\EMP:=\{\mu_\cdot:\mathscr{Q}\rightarrow\mathscr{M}(\mathscr{X}),\varpi\mapsto\mu_\varpi \,\mbox{with}\,ess \sup\|\mu_\varpi\|<\infty\}$$ denote the space of random variables essentially bounded by $\mathscr{M}(\mathscr{X})$. By \cite[page 15]{Bog93}, $\EMP$ can be identified with the dual of $\LE$ with duality given by $$\langle \psi,\mu\rangle=\int_{\mathscr{Q}}(\int_{\mathscr{X}}\psi(\varpi,x)d\mu_\varpi(x))d\mathbb{P}(\varpi).$$
	%By \cite[p. 15]{Bog93}, we know that $\MP$ is a compact, convex, metrizable space 
	Consequently, $\MP$ inherits the narrow topology from $\EMP$. Since $\MP$ is always endowed with the narrow topology, we frequently use the notation $\MP$ to represent the space $(\MP,w^*)$ equipped with the narrow topology. 
	
	\begin{proposition}\label{pro4.8}
		Suppose $\psi: \MP \rightarrow \mathbb{R}$ is a functional that is continuous in the narrow topology and affine. Then there exists a function $h \in \LE$ such that
		\begin{equation}\label{equa19}
			\psi(\nu)=\langle h, \nu\rangle=\int h d \nu \quad \text { for all } \nu \in \MP
		\end{equation}
		
	\end{proposition}
	
	\begin{proof}
		Write $K=\mathcal M_{\mathbb P}(\Phi)$ and $\nu(f)=\int f\,d\nu$. We first show that $\psi$ can be approximated uniformly on $K$ by functions of the form $\nu\mapsto\nu(f)$ with $f\in\mathbf L(\mathscr Q,C(\mathscr X))$. For $\varepsilon>0$, the two sets
		\(
		\{(\nu,\psi(\nu)-\varepsilon):\nu\in K\},\,
		\{(\nu,\psi(\nu)+\varepsilon):\nu\in K\}
		\)
		are disjoint compact convex subsets of the product of the dual of $\mathbf L(\mathscr Q,C(\mathscr X))$ with $\mathbb R$, where the dual carries the weak-star topology. By strict separation there are $f\in\mathbf L(\mathscr Q,C(\mathscr X))$ and $c,r\in\mathbb R$ such that
		\[
		\nu(f)+c(\psi(\nu)-\varepsilon)<r<
		\nu(f)+c(\psi(\nu)+\varepsilon)\,(\nu\in K).
		\]
		
		It follows that $c>0$ and
		$\sup\limits_{\nu\in K}|\psi(\nu)-\nu((r-f)/c)|<\varepsilon$.
		
		We next show how to control the norm of a potential without changing its integral against any $\nu\in K$. For $f\in\mathbf L(\mathscr Q,C(\mathscr X))$ write $A_n=n^{-1}S_n(f)$ and set
		\( u_n(\varpi)=\max\limits_{x\in\mathscr X}A_n(\varpi,x),\)
		\( \ell_n(\varpi)=\min_{x\in\mathscr X}A_n(\varpi,x),\) \( c_n(\varpi)=\tfrac12(u_n(\varpi)+\ell_n(\varpi)),\) 
		\(C_n=\int_\mathscr Q c_n,d\mathbb P .\)
		
		These extrema are measurable and integrable by the argument in Proposition~\ref{LU-alpha=beta=gamma=delta}. Let $f_n=A_n-c_n\circ\pi+C_n$. Then $\nu(A_n)=\nu(f)$, and $\nu(c_n\circ\pi)=C_n$. Thus $\nu(f_n)=\nu(f)$ for all $\nu\in K$. The extreme values of $f_n(\varpi,\cdot)$ are $C_n\pm(u_n(\varpi)-\ell_n(\varpi))/2$. Consequently,
		\[
		\begin{aligned}
			\|f_n\|_{\mathbb P}
			&=\tfrac12\int_\mathscr Q(u_n-\ell_n)\,d\mathbb P+|C_n|
			=\max\left\{\int_\mathscr Q u_n\,d\mathbb P,-\int_\mathscr Q \ell_n\,d\mathbb P\right\}\\
			&\longrightarrow\max\{\alpha(f),\alpha(-f)\}
			=\sup_{\nu\in K}|\nu(f)| .
		\end{aligned}
		\]
		The limit follows by applying Proposition~\ref{LU-alpha=beta=gamma=delta} to $f$ and $-f$.
		
		Choose $h_j\in\mathbf L(\mathscr Q,C(\mathscr X))$ with $\sup\limits_{\nu\in K}|\psi(\nu)-\nu(h_j)|<2^{-j}$ for $j\geqslant1$. Then $\sup\limits_{\nu\in K}|\nu(h_{j+1}-h_j)|<3\cdot2^{-j-1}$. Applying the preceding construction to $h_{j+1}-h_j$, choose $f_j$ satisfying
		\( \nu(f_j)=\nu(h_{j+1}-h_j)\), \(\nu\in K\),\(
		\|f_j\|_{\mathbb P}<2^{1-j}.
		\)
		The series $h=h_1+\sum\limits_{j\geqslant1}f_j$ converges in $\mathbf L(\mathscr Q,C(\mathscr X))$. Integrating the partial sums against any $\nu\in K$, we have that $\nu(h)=\lim_j\nu(h_j)=\psi(\nu)$.
	\end{proof}

	\begin{theorem}\label{them4.9} Suppose that $\mathcal M_{\mathbb P}^{e}(\Phi)$ is a nonempty closed subset of $\mathcal M_{\mathbb P}(\Phi)$. For every nonempty $S\subseteq\mathcal M_{\mathbb P}^{e}(\Phi)$,  there exists $g\in\mathbf L(\mathscr Q,C(\mathscr X))$ such that $\mathcal M_{\max}(g)=\overline{\operatorname{co}}(S)$. For a single $\mu\in\mathcal M_{\mathbb P}^{e}(\Phi)$, the conclusion $\mathcal M_{\max}(g)=\{\mu\}$ holds without the assumption that $\mathcal M_{\mathbb P}^{e}(\Phi)$ is closed.
	\end{theorem}
	\begin{proof}
		Write $K=\mathcal M_{\mathbb P}(\Phi)$. Since $\mathcal M_{\mathbb P}^{e}(\Phi)$ is nonempty, $\mathbb P$ is the projection of an ergodic measure under $\pi$. By $\pi\circ\Phi=\vartheta\circ\pi$, $\mathbb P$ is ergodic for $\vartheta$. By Proposition~\ref{pro3.6}(iii), $K$ is a compact metrizable Choquet simplex whose set of extreme points is $\mathcal M_{\mathbb P}^{e}(\Phi)$.
		Suppose first that $\mathcal M_{\mathbb P}^{e}(\Phi)$ is closed. Then $\overline S$ is compact and consists entirely of extreme points. Put $D=\overline{\operatorname{co}}(S)$.  Let $\mathcal P(S)$ denote the space of Borel probability measures
		on $S$ and define the  barycenters map
		\[
		b\colon\mathcal P(S)\to\mathcal M_{\mathbb P}(\Phi),
		\qquad b(\tau):=\int_S \nu\,d\tau(\nu).
		\]
		Since $\tau_n\to\tau$ in the narrow topology,
		\[
		b(\tau_n)(h)
		=\int_S \nu(h)\,d\tau_n(\nu)
		\rightarrow
		\int_S \nu(h)\,d\tau(\nu)
		=b(\tau)(h)
		\,\text{for every } h\in\mathbf L(\mathscr Q,C(\mathscr X)),
		\]
		thus $b$ is continuous and affine. Hence
		\(
		b(\mathcal P(S))
		=\left\{\int_S\nu\,d\tau(\nu):\tau\in\mathcal P(S)\right\}
		\)
		is compact and convex.
		Since finitely supported probability measures are dense in \(\mathcal P(S)\) and their barycenters form \(\overline{\operatorname{co}}(S)\), thus
		\(b(\mathcal P(S))=\overline{\operatorname{co}}(S)=D. \)
		By uniqueness of the representing measure on the extreme points, $\nu\in D$ if and only if $\tau_\nu(\overline S)=1$.
		By Propositions~ \ref{pro4.7} and  \ref{pro4.8}, there exists $h\in\mathbf L(\mathscr Q,C(\mathscr X))$ such that $\nu(h)=0$ on $D$ and $\nu(h)>0$ on $K\setminus D$. For the potential $g=-h$ we obtain $\alpha(g)=0$ and $\mathcal M_{\max}(g)=D$.
		
		Finally, every ergodic $\mu\in K$ is extreme in $K$. Thus $\{\mu\}$ is itself a closed face, and the last construction applies to $D=\{\mu\}$ irrespective of whether $\mathcal M_{\mathbb P}^{e}(\Phi)$ is closed.
	\end{proof}

	\section{Generically fully supported}\label{sec:fullysupported}

	In this section, we assume that $\mathscr{Q}$ is a compact metric space and that
	$\mathbb{P}$ is a purely atomic probability measure.
	More precisely, there exists an at most countable set
	\(
	\mathscr{Q}_0=\{\varpi_j:j\in J\}\subset\mathscr{Q}
	\)
	such that
	\(
	\mathbb{P}(\mathscr{Q}_0)=1\)
	and \(\mathbb{P}(\{\varpi_j\})>0\)
	for every \(j\in J\).
	
	Since $\vartheta$ is invertible and preserves
	$\mathbb{P}$, each point of $\mathscr{Q}_0$
	belongs to a finite periodic orbit of $\vartheta$.
	Indeed, for every $\varpi\in\mathscr{Q}_0$ and
	$n\in\mathbb{Z}$, we have
	\(
	\mathbb{P}(\{\vartheta^n\varpi\})
	=\mathbb{P}(\{\varpi\})>0.\)
	Consequently, the orbit of $\varpi$ must be finite.
	In particular, if $\vartheta$ is ergodic, then
	$\mathbb{P}$ is supported on a single periodic orbit.
	
	We introduce an additional condition under which
	every maximizing measure has full fiber support
	for a generic potential $\psi\in\LE$.

	For any two random compact sets $A$ and $B$, we write $A\cap B=\emptyset$ mod $\mathbb P$, if there is a set $\mathscr{Q}_{A,B}\in\mathscr{F}$ of positive $\mathbb{P}$ measure such that $A_{\varpi}\cap B_{\varpi}=\emptyset$ for any $\varpi\in \mathscr{Q}_{A,B}$. A random compact set $A$ is called proper if there is a set $\mathscr{Q}_{A}\in\mathscr{F}$ of positive $\mathbb{P}$ measure such that $A_{\varpi}\subsetneqq \mathscr{X}$ for any $\varpi\in \mathscr{Q}_{A}$. 
	
	A random compact set $A$ is proper if $\mathbb P\{\varpi:A_\varpi\subsetneq\mathscr X\}>0$.
	\begin{ca}
		For every proper random compact invariant set $A$
		and every $\mu\in\MP$ satisfying
		\(\operatorname{supp}(\mu_\varpi)
		\subseteq A_\varpi
		\,\text{for }\mathbb P\text{-a.e. }\varpi,
		\)
		there exists a sequence of random periodic measures
		$\{\mu_n\}_{n\geqslant1}$ converging to $\mu$ in the narrow topology,
		such that, for every $n\geqslant1$,
		\(
		\mathbb P\left(
		\left\{\varpi\in\mathscr Q:
		\operatorname{supp}((\mu_n)_\varpi)
		\cap A_\varpi=\varnothing
		\right\}\right)>0.\)
	\end{ca}

	Indeed, since periodic points are dense in
	$\mathscr{X}$, there exists a periodic orbit measure
	$\nu$ whose support is disjoint from $A$. Let
	\(\lambda_n=\left(1-\frac1n\right)\mu+\frac1n\nu.
	\) Since $A$ is closed, the set
	\(
	U_A:=\{\eta\in\mathcal M(f|_{\mathscr X}):
	\eta(\mathscr X\setminus A)>0\}
	\)
	is weak$^*$ open and contains $\lambda_n$ for every $n\geqslant 1$. Fix a metric $\rho$ inducing the weak$^*$ topology.
	By the density of periodic orbit measures
	\cite{sk},
	we may choose periodic orbit measures $\mu_n\in U_A$
	such that $\rho(\mu_n,\lambda_n)<1/n$.
	Since $\lambda_n\to\mu$, we have  $\mu_n\to\mu$.
	Since $A$ is invariant, it follows that
	$\operatorname{supp}(\mu_n)\cap A=\emptyset$ for every $n$.
	Consequently, when the base space is a singleton,
	the system $f|_{\mathscr{X}}$ satisfies Condition A. In addition, the earliest conclusion regarding full support can be found in \cite{MR1892849}.

	Denote $$F S\left(\LE\right):=\{\psi \in \LE:~\text{any}~ \mu\in\mathcal{M}_{\max}(\psi)~ \text{has full support}\}.$$ 
	%The main result of this section is the following theorem.

	\begin{theorem}\label{4.10}
		Assume that $\mathbb P$ is purely atomic and
		that the continuous RDS $\varphi$ satisfies
		Condition A. Then the set
		\(FS(\LE)
		\)
		is a dense $G_\delta$ subset of $\LE$.
		In particular, for a generic potential
		$\psi\in\LE$, there exists a unique
		$\psi$-maximizing measure $\mu$, and
		\(
		\operatorname{supp}(\mu_\varpi)=\mathscr X
		\,\text{for}\,\mathbb P\text{-a.e. }\varpi.
		\)
	\end{theorem}
	
	\begin{proof}
		Write $K=\MP$ and for $\nu\in K$ denote
		$\nu(f)=\int_{\OX}f\,d\nu$. Since $\mathbb P$ is purely atomic,
		there is an at most
		countable set $\mathscr Q_0=\{\varpi_j:j\in J\}$ of positive-mass points
		with $\mathbb P(\mathscr Q_0)=1$. Put $\mathscr Q_j=\{\varpi_j\}$
		for $j\in J$. Since $\vartheta$ is invertible and $\mathbb P$-invariant, the set $\mathscr Q_0$ is $\vartheta$-invariant.
		
		If $\mathscr X$ consists of a single point, $K$ is a singleton,
		and both conclusions are immediate.
		Otherwise, let $(U_i)_{i\geqslant 1}$ be a countable basis of nonempty proper
		open subsets of $\mathscr X$. For $i\geqslant1$ and $j\in J$, define
		\(
		K_{ij}=\{\nu\in K:\nu(\mathscr Q_j\times U_i)=0\},
		\)
		and
		\(
		C_{ij}=\{\psi\in\LE:
		\mathcal M_{\max}(\psi)\cap K_{ij}\ne\varnothing\}.
		\)
		Since
		$\nu(\mathscr Q_j\times U_i)=\mathbb P(\mathscr Q_j)\nu_{\varpi_j}(U_i)$,
		we have that,
		\(FS(\LE)^c=\bigcup\limits_{i\geqslant1,\ j\in J} C_{ij}.\)

		Define 
		\(q_{ij}(\varpi,x)=
		\mathbf 1_{\mathscr Q_j}(\varpi)\,d(x,\mathscr X\setminus U_i)\in\LE.\)
		It is strictly positive precisely on
		$\mathscr Q_j\times U_i$. Thus
		\(
		K_{ij}=\{\nu\in K:\nu(q_{ij})=0\},\)
		which is closed by narrow continuity of integration.
		In particular, $K_{ij}$ is compact. Suppose that $\psi_n\in C_{ij}$
		and $\|\psi_n-\psi\|_{\mathbb P}\to0$. Choose
		$\mu_n\in\mathcal M_{\max}(\psi_n)\cap K_{ij}$. By the compactness of \(K_{ij}\), there exists a subsequence of \(\{\mu_n\}\) converging narrowly to some \(\mu\in K_{ij}\).
		For all $\eta\in K$,
		\(|\eta(\psi_n)-\eta(\psi)|\leqslant\|\psi_n-\psi\|_{\mathbb P}.
		\)
		Taking suprema, we have that
		$|\alpha(\psi_n)-\alpha(\psi)|\leqslant\|\psi_n-\psi\|_{\mathbb P}$.
		Since $\mu_n(\psi_n)=\alpha(\psi_n)$, it follows by narrow
		continuity that $\mu(\psi)=\alpha(\psi)$. Hence $\psi\in C_{ij}$,
		and $C_{ij}$ is closed.
		
		Fix $\psi\in C_{ij}$. Choose a maximizing measure
		$\mu\in\mathcal M_{\max}(\psi)\cap K_{ij}$. Since $K_{ij}$ is compact
		and metrizable, let $(\nu_m)_{m\geqslant1}$ be a dense sequence in $K_{ij}$.
		Define
		\(\rho=\sum\limits_{m=1}^{\infty}2^{-m}\nu_m\in K_{ij},\)
		\(A_\varpi=\operatorname{supp}(\rho_\varpi)\)
		\((\varpi\in\mathscr Q_0).
		\)
		By invariance of $\rho$ and uniqueness of disintegration,
		$\rho_{\vartheta\varpi}=(\varphi_\varpi)_*\rho_\varpi$ on
		$\mathscr Q_0$. Then
		\(\varphi_\varpi(A_\varpi)=A_{\vartheta\varpi}\)
		\((\varpi\in\mathscr Q_0).
		\)
		For $\varpi\in\mathscr Q\setminus\mathscr Q_0$, set
		\(A_\varpi=\bigcap\limits_{r\geqslant0}
		\varphi_{\vartheta^{-r}\varpi}^{r}(\mathscr X).
		\) Since the sets forming this intersection are nested, nonempty and compact, the continuity of \(\varphi_\varpi\) yields
		\(
		\varphi_\varpi(A_\varpi)=A_{\vartheta\varpi}.
		\)
		For each $x\in\mathscr X$, the distance $d(x,A_\varpi)$ is measurable
		on the countable set $\mathscr Q_0$ and on its null complement.
		Since $\rho\in K_{ij}$, we have
		$A_{\varpi_j}\subset\mathscr X\setminus U_i\subsetneq\mathscr X$.
		As $\mathbb P(\mathscr Q_j)>0$, the random compact set $A$ is proper.
		
		For each $\varpi\in\mathscr Q_0$, we have that
		$\rho_\varpi=\sum\limits_{m\geqslant1}2^{-m}(\nu_m)_\varpi$.
		It follows that $(\nu_m)_\varpi(A_\varpi)=1$ for every $m$.
		The function $q_A(\varpi,x)=d(x,A_\varpi)\in\LE$,
		and therefore $\nu_m(q_A)=0$ for every $m$. By density of
		$(\nu_m)$ and narrow continuity of $\nu\mapsto\nu(q_A)$, we obtain
		\(\nu(q_A)=0\,\text{for every }\nu\in K_{ij}.
		\)
		Since $q_A$ is nonnegative and vanishes precisely on the graph of $A$,
		every $\nu\in K_{ij}$ is supported by $A$.
		
		Let $\varepsilon>0$. Applying Condition A to $A$ and the maximizing
		measure $\mu$, choose a random periodic measure $\lambda\in K$
		such that
		\(\lambda(\psi)>\alpha(\psi)-\varepsilon,\)
		\(\mathbb P(D)>0,
		\)
		where $S_\varpi=\operatorname{supp}(\lambda_\varpi)$ and
		\(D=\{\varpi\in\mathscr Q_0:A_\varpi\cap S_\varpi=\varnothing\}.\)
		
		Define
		\[
		h(\varpi,x)=
		\begin{cases}
			\displaystyle\frac{1}{\mathbb P(D)}
			\frac{d(x,A_\varpi)}
			{d(x,A_\varpi)+d(x,S_\varpi)},&\varpi\in D,\\[7pt]
			0,&\varpi\notin D.
		\end{cases}
		\]
		On $D$, the sets $A_\varpi$ and $S_\varpi$ are disjoint
		compact sets, so the denominator is strictly positive.
		Since $D\subset\mathscr Q_0$ is a measurable subset,
		$h$ is jointly measurable and continuous in each fiber. On $D$,
		$h$ vanishes on $A_\varpi$ and equals $\mathbb P(D)^{-1}$ on
		$S_\varpi$. In particular,
		\(
		\|h\|_{\mathbb P}=1,\)  \(\lambda(h)=1\), \(\nu(h)=0\) for every \(\nu\in K_{ij}.\)
		Set $\psi_\varepsilon=\psi+2\varepsilon h$. Then
		$\|\psi_\varepsilon-\psi\|_{\mathbb P}=2\varepsilon$, and
		\(\lambda(\psi_\varepsilon)
		=\lambda(\psi)+2\varepsilon>\alpha(\psi)+\varepsilon.
		\)
		On the other hand, for every $\nu\in K_{ij}$,
		\(\nu(\psi_\varepsilon)=\nu(\psi)\leqslant\alpha(\psi).
		\)
		Hence $\mathcal M_{\max}(\psi_\varepsilon)\cap K_{ij}=\varnothing$,
		so $\psi_\varepsilon\notin C_{ij}$. Since $\varepsilon$ can be
		arbitrarily small, $C_{ij}$ has empty interior.
		
		Every $C_{ij}$ is therefore closed and nowhere dense.
		By the Baire category theorem,
		\(FS(\LE)=\bigcap\limits_{i\geqslant1,\ j\in J}C_{ij}^{\,c}
		\)
		is dense and $G_\delta$. Intersecting it with the residual set of potentials
		having a unique maximizing measure from Theorem~\ref{4.2} yields the
		last assertion.
	\end{proof}
	
	In \cite{huang19, HLZ}, Lian, Huang and Lu considered the case that $\varphi$ is a $C^2$ Anosov RDS on a closed manifold $\mathscr{X}$ and topologically mixing on fibers, that is, 
	for every $\ox\in\OX$ there is a splitting of the tangential fiber of $\mathscr{X}_{\varpi}:=\{\varpi\}\times \mathscr{X}$ at $x$
	\[
	T_x\mathscr{X}_{\varpi}=E_{\ox}^u \oplus E_{\ox}^{s}.
	\]
	This splitting depends continuously on $\oxinOX$ with $\dim E_{\ox}^u,$ and $ \dim E_{\ox}^s $ both being positive. It satisfies the following conditions
	\[
	D_x\varphi_{\varpi} E_{\ox}^u=E_{\Phi\ox}^u, \ \ \ D_x\varphi_{\varpi} E_{\ox}^{s}= E_{\Phi\ox}^{s}.
	\]
	Additionally, the following inequalities hold:
	\begin{equation*}
		\left\{\begin{array}{ll}
			|D_x\varphi_{\varpi} \xi| \geqslant e^{\ld_0} |\xi|, \ \ \ &\forall\ \xi \in  E_{\ox}^u, \\
			|D_x\varphi_{\varpi}\eta| \leqslant  e^{-\ld_0}|\eta|, \ \ \ &\forall\ \eta \in  E_{\ox}^{s},
		\end{array}
		\right.
	\end{equation*}
	where $\lambda_0>0$ is a constant.
	Furthermore, for any nonempty open sets $U,V\subset \mathscr{X}$, there exists $N>0$ such that for any $n\geqslant N$ and $\oinO$
	\[\Phi^n(\{\varpi\} \times U)\bigcap (\{\vartheta^n\varpi\}\times V)\neq \emptyset.\]
	We use the density of random periodic measures among invariant probability measures with marginal $\mathbb P$.
	
	\begin{lemma}\label{lem6.2}\cite[Theorem C]{huang19}\label{4.9} (see also \cite[Theorem 2.1]{HLZ})
		Assume that $\mathscr Q$ is a compact metric space, that $\vartheta$
		is a homeomorphism,
		and that $\mathscr F$ is the $\mathbb P$-completion of the Borel
		$\sigma$-algebra. Let $\mathscr X$ be a connected compact smooth
		Riemannian manifold without boundary. Assume further that
		\[
		\mathscr Q\longrightarrow\operatorname{Diff}^2(\mathscr X),
		\qquad \varpi\longmapsto\varphi_\varpi
		\]
		is continuous in the $C^2$ topology. If $\varphi$ is uniformly
		Anosov on fibers and topologically mixing on fibers, then
		$\MpP$ is dense in $\MP$ in the narrow topology.
	\end{lemma}

	\begin{lemma}\label{l4.10}
		Under the hypotheses of Lemma~\ref{lem6.2}, assume additionally that the measure $\mathbb P$ is purely atomic.
		Then $\varphi$ satisfies Condition A.
	\end{lemma}
	
	\begin{proof}
		Let $A$ be a proper random compact invariant set and
		$\mu\in\MP$ with $\mu(A)=1$. By pure atomicity and properness,
		there exists $\varpi_0$ with $\mathbb P(\{\varpi_0\})>0$ and
		$A_{\varpi_0}\subsetneq\mathscr X$. Since $\vartheta$ preserves
		$\mathbb P$, its orbit is finite. Let $k$ be its least period and
		write $\varpi_r=\vartheta^r\varpi_0$, $0\leqslant r<k$. Set
		\(C_0=\{\varpi_0,\ldots,\varpi_{k-1}\},\) 
		\(R=\varphi_{\varpi_0}^{k},\)
		\( F_r=\varphi_{\varpi_0}^{r}.\)
		
		By fiber hyperbolicity and fiber mixing at multiples of $k$,
		$R$ is a topologically mixing Anosov diffeomorphism.
		The set $A_{\varpi_0}$ is $R$-invariant, and \(
		R_*\mu_{\varpi_0}=\mu_{\varpi_0},\) \(\mu_{\varpi_r}=(F_r)_*\mu_{\varpi_0}.\)
		$R$ has periodic specification, so its periodic points are dense.
		Choose a periodic point outside $A_{\varpi_0}$ and denote its orbit
		measure by $\eta$. Set
		$q(x)=d(x,A_{\varpi_0})$ and
		$\sigma_n=(1-1/n)\mu_{\varpi_0}+\eta/n$.
		The measure $\sigma_n$ belongs to the weakly open set
		$\{\nu:\int q\,d\nu>0\}$.
		By density of periodic orbit measures \cite{sk}, we can choose
		a periodic orbit measure $\lambda_n$ within $1/n$ of $\sigma_n$
		in a compatible weak metric, with $\int q\,d\lambda_n>0$.
		By invariance of $A_{\varpi_0}$, 
		\(\lambda_n\to\mu_{\varpi_0}\,\text{in the weak-star topology},
		\,
		\operatorname{supp}(\lambda_n)\cap A_{\varpi_0}=\varnothing.
		\)
		Let $x_n$ be a periodic point of  $R$ with least period $p_n$ such that $\lambda_n=\frac{1}{p_n}\sum\limits_{j=0}^{p_n-1}\delta_{R^j(x_n)}$.
		By Lemma~\ref{4.9}, choose random periodic measures
		$\rho_n\to\mu$ in the narrow topology, represented by Borel sections $g_n$ of
		period $N_n$. Define
		\[
		g_n'(\varpi)=
		\begin{cases}
			F_r(x_n),&\varpi=\varpi_r,\, 0\leqslant r<k,\\
			g_n(\varpi),&\varpi\notin C_0.
		\end{cases}
		\]
		Since $C_0$ is a finite invariant Borel set, $g_n'$ is Borel and
		has period $N_n$ outside $C_0$. Since $R^{p_n}x_n=x_n$, we have
		\(
		(\widetilde{\varphi}^{kp_n}g_n')(\varpi_r)
		=F_r(R^{p_n}x_n)
		=F_r(x_n)
		=g_n'(\varpi_r)
		\)
		for every $0\leqslant r<k$.
		Thus, $kp_n$ is a period of $g_n'$ on $C_0$.
		For $L_n=\operatorname{lcm}(N_n,kp_n)$, we have
		$\widetilde\varphi^{L_n}g_n'=g_n'$. Let
		\(
		\nu_n=\frac1{L_n}\sum\limits_{s=0}^{L_n-1}
		\mu_{\widetilde\varphi^s g_n'}\in\MpP .
		\)
		Outside $C_0$, the conditional measures of $\nu_n$ and $\rho_n$
		coincide almost everywhere. At $\varpi_0$, we have
		$(\widetilde\varphi^{jk+s}g_n')(\varpi_0)
		=R^{j+\mathbf1_{\{s>0\}}}x_n$ for $0\leqslant s<k$ and $j\geqslant0$.
		Hence
		$(\nu_n)_{\varpi_0}=\lambda_n$, and 
		\(
		(\nu_n)_{\varpi_r}=(F_r)_*\lambda_n,\, 0\leqslant r<k.
		\)
		Thus, for every $f\in\LE$,
		\begin{align*}
			\int f\,d\nu_n
			=\int\mathbf1_{C_0^c}f\,d\rho_n+\sum_{r=0}^{k-1}\mathbb P(\{\varpi_r\})
			\int_{\mathscr X}f(\varpi_r,F_r(x))\,d\lambda_n(x).
		\end{align*}
		Since $\rho_n\to\mu$ narrowly and $\lambda_n\to\mu_{\varpi_0}$
		weakly, the two terms converge respectively to
		$\int\mathbf1_{C_0^c}f\,d\mu$ and $\int\mathbf1_{C_0}f\,d\mu$.
		Here $f(\varpi_r,\cdot)$ is continuous because each
		$\varpi_r$ has positive probability. Hence $\nu_n\to\mu$ narrowly.
		Moreover,
		\(
		\operatorname{supp}((\nu_n)_{\varpi_0})
		\cap A_{\varpi_0}=\varnothing .
		\)
		Since $\mathbb P(\{\varpi_0\})>0$,  then $\varphi$ satisfies Condition A.
	\end{proof}
	
	Combining Lemma \ref{4.9}, Lemma \ref{l4.10} and Theorem \ref{4.10}, we have the following result.
	
	\begin{corollary}
		Under the hypotheses of Lemma~\ref{lem6.2}, suppose in addition that $\mathbb P$ is purely atomic. Then a generic $\psi\in\mathbf L(\mathscr Q,C(\mathscr X))$ has a unique maximizing measure $\mu$, and $\operatorname{supp}(\mu_\varpi)=\mathscr X$ for $\mathbb P$-a.e. $\varpi$.
		%If $\varphi$ is random Anosov and topological mixing on fibers and $(\mathscr{Q}, \mathscr{F}, \mathbb{P})$ is a good probability space, then a generic function in $\LE$ has a unique maximizing measure, and this measure has full support.
	\end{corollary}

	\begin{remark}
		Random periodic measures need not be ergodic,
		even over an ergodic base
		(see \cite[Remark 2.4]{huang19}).
		For example, let $\mathscr Q=\mathscr X=\{0,1\}$,
		$\mathbb P=\frac12(\delta_0+\delta_1)$,
		$\vartheta(\varpi)=1-\varpi$, and $\varphi_\varpi(x)=1-x$.
		
		The two constant sections $g_i(\varpi)=i$, $i=0,1$,
		form a random periodic orbit of period two.
		Its periodic measure is
		\(
		\mu=\frac12(\mu_{g_0}+\mu_{g_1})
		=\frac14\sum\limits_{i,j=0}^{1}\delta_{(i,j)}.\)
		
		The skew product preserves the diagonal
		$D=\{(0,0),(1,1)\}$ and $\mu(D)=1/2$.
		Thus, $\mu$ is nonergodic.
		
		The density result in Lemma~\ref{4.9} concerns
		random periodic measures.
		The relevant closedness hypotheses in
		Theorem~\ref{them4.9} must be verified separately.
		
		The fiberwise Anosov systems with topological
		mixing considered in this section provide an
		application of Theorem~\ref{4.10}.
		Section~\ref{sec:zerotemperaturelimits} addresses
		random bundle dynamical systems under strong
		expansiveness and specification.
	\end{remark}

	\section{Zero-temperature limits and maximizing measures}\label{sec:zerotemperaturelimits}
	
	One of the classical links between ergodic optimization and thermodynamic formalism is provided by the zero-temperature limit of equilibrium states. For deterministic systems, accumulation points of equilibrium states associated with the scaled potentials $t\psi$, as $t\to\infty$, are maximizing measures of $\psi$. We show that an analogous phenomenon holds for random dynamical systems.

	Throughout this section, we consider strongly expansive random dynamical
	systems satisfying specification. When applying the Gibbs and
	equilibrium-state results of Gundlach and Kifer \cite{V.M.Gundlach2000},
	we assume additionally that the base transformation is invertible and
	ergodic and that the potential and integrability hypotheses of the
	corresponding results are satisfied.
	
	\subsection{Gibbs equilibrium state and maximizing measures}
	For a RDS $\varphi$ on $(\mathscr{X},d)$ associated with the Lebesgue space $(\mathscr{Q},\mathscr{F},\mathbb{P})$, $\mathscr{F}$ is complete, separable, and separated points. $\mathscr{E}\subset\OX$ measurable with respect to the product $\sigma$-algebra $\mathscr{F}\otimes\mathscr{B}$ and the fibers $\mathscr{E}_\varpi:=\{y\in \mathscr{X}: (\varpi,y)\in\mathscr{E},\varpi\in\mathscr{Q}\}.$ $\Phi$ is the corresponding skew product of $\varphi$. We will consider the invertible case in which $\varphi(\varpi)$ are homeomorphisms. Observe that $\Phi^{n}(\varpi, x)=\left(\vartheta^{n} \varpi, \varphi_{\varpi}^{n} x\right),$ where $\varphi_{\varpi}^{n}=\varphi_{\vartheta^{n-1} \varpi} \cdots \varphi_{\vartheta \varpi},$ $\varphi^{-n}_ \varpi=(\varphi_{\varpi}^{n})^{-1} =\varphi_{\vartheta^{-n}\varpi}^{-1}\circ\cdots\circ\varphi_{\vartheta^{-1}\varpi}^{-1}$ and $\varphi^0_\varpi=id_{\mathscr{X}}.$ 
	For integers $m<n$ we use the metric $d^\varpi_{\varepsilon;m,n}$ of Section~2.3.
	Let us introduce the notation $B_y(\varpi,\varepsilon;m,n)=\{z\in\mathscr{E}_\varpi:d_{\varepsilon;m,n}^\varpi(y,z)\leqslant 1 \}.$ A set $F\subset\mathscr{E}_\varpi$ is termed $(\varpi,\varepsilon;m,n)$-separated if for any $y\neq z$ one obtains that $d_{\varepsilon;m,n}^\varpi(y,z)>1$. Since $\mathscr{E}_\varpi$ is compact for $\varpi\in\mathscr{Q}$, let $s_{m,n}(\varepsilon;\varpi)$ denote the maximal number of $(\varpi,\varepsilon;m,n)$-separated set of $\mathscr{E}_\varpi$. 
	
	For $\psi\in\LE$, $m,n\in \mathbb{Z}$, a positive random variable $\varepsilon$, $\varpi\in\mathscr{Q}$, and an $(\varpi,\varepsilon;m,n)$-separated set $F\subset \mathscr{E}_\varpi$, define 
	$$Z_{m,n}(\varpi,\psi,F):=\sum\limits_{x\in F}\exp{\mathcal{S}_{m,n}\psi(\varpi,x)},$$
	where$$\mathcal{S}_{m,n}\psi(\varpi,x)=\sum\limits_{i=m}^{n-1}\psi(\vartheta^i\varpi,\varphi^i_\varpi(x))=\sum\limits_{i=m}^{n-1}\psi\circ\Phi^i(\varpi,x),$$
	$$\begin{aligned}\Pi_{\Phi}(\psi)(\varpi,\varepsilon;m,n)=&\sup\{Z_{m,n}(\varpi,\psi,F): F\, \text {is an}\, (\varpi,\varepsilon;m,n)-\text {separated}\\& \text {set of}\, \mathscr{E}_\varpi\},\end{aligned}$$
	In the limit defining relative topological pressure, $\varepsilon$ ranges over positive real constants \cite[Definition~1.3]{V.M.Gundlach2000}. For $m<n$ the bijection $\varphi_\varpi^m$ preserves separation and the corresponding weights after shifting the time interval. Thus
	\[
	\Pi_\Phi(\psi)(\varpi,\varepsilon;m,n)
	=\Pi_\Phi(\psi)(\vartheta^m\varpi,\varepsilon;0,n-m).
	\]
	Since $\vartheta$ preserves $\mathbb P$, integration of the logarithms gives the same value on the two intervals. Every sufficiently large length $n-m$ can be realized with both $-m$ and $n$ tending to infinity. Consequently, as in \cite[ Remark~1.4]{V.M.Gundlach2000},
	\[
	\begin{aligned}
		\Pi_\Phi(\psi)(\varepsilon)
		&=\limsup_{n\to\infty}\frac1n\int_\mathscr Q
		\log\Pi_\Phi(\psi)(\varpi,\varepsilon;0,n)\,d\mathbb P(\varpi),\\
		\Pi_\Phi(\psi)&=\lim_{\varepsilon\downarrow0}\Pi_\Phi(\psi)(\varepsilon).
	\end{aligned}
	\]
	The last limit exists by monotonicity. The expansivity characteristic $\varepsilon_0$ in Definition~\ref{def2.6} may still depend on $\varpi$.

	Let $\mathscr E$ be a random compact invariant bundle with nonempty
	fibers, and let \(
	K_{\mathscr E}
	=\{\mu\in\MP:\mu(\mathscr E)=1\}.
	\)
	We assume that $K_{\mathscr E}$ is nonempty. The function
	$d_{\mathscr E}(\varpi,x)=d(x,\mathscr E_\varpi)\in\LE$.
	Since $\mu(\mathscr E)=1$ if and only if $\int d_{\mathscr E}\,d\mu=0$,
	$K_{\mathscr E}$ is closed in $\MP$ in the narrow topology and hence compact and
	metrizable. For $\mu\in K_{\mathscr E}$, let $h_\mu(\varphi)$ be the entropy of $\Phi$ conditional on the base $\pi^{-1}\mathcal F$ on $\mathscr E$. With the above definition of pressure, the variational principle \cite{Kifer01,Kifer06} takes the form
	\begin{equation}\label{eq:pressure-vp}
		\Pi_\Phi(\psi)=\sup_{\mu\in K_{\mathscr E}}\left(h_\mu(\varphi)+\int\psi\,d\mu\right).
	\end{equation}
	For an ergodic base this is \cite[Proposition~1.6]{V.M.Gundlach2000}. For an ergodic base, this is \cite[Proposition~1.6]{V.M.Gundlach2000}.
	For a general invertible measure-preserving base, apply
	\cite[Theorem~4]{MaChen2009} to the additive sequence
	$f_n=S_{0,n}\psi$. The pressure defined in~\cite[Eq.~(5)]{MaChen2009}
	agrees with $\Pi_\Phi(\psi)$ by the time-shift identity above.
	Since the fibers are nonempty, singleton separated sets give
	$\Pi_\Phi(\psi)\geq-\|\psi\|_{\mathbb P}>-\infty$.
	Moreover, for every $\mu\in K_{\mathscr E}$, invariance yields
	\[
	\frac{1}{n}\int f_n\,d\mu=\int\psi\,d\mu.
	\]
	Hence the variational principle gives~\eqref{eq:pressure-vp}.

	We also define the maximal ergodic average and the maximizing set
	on the bundle by
	\[
	\alpha_{\mathscr E}(\psi)=
	\max_{\mu\in K_{\mathscr E}}\int\psi\,d\mu,\qquad
	\mathcal M_{\max,\mathscr E}(\psi)=
	\left\{\mu\in K_{\mathscr E}:
	\int\psi\,d\mu=\alpha_{\mathscr E}(\psi)\right\}.
	\]
	The maximum exists by compactness and narrow continuity of integration.
	In the full-product case $\mathscr E=\OX$, these agree with
	$\alpha(\psi)=\beta(\psi)$ and $\mathcal M_{\max}(\psi)$
	from Section~3.

	With the same expansivity characteristic $\varepsilon_0$ as in the definition of $K_\psi$, set
	\[
	K_\psi^-(\varpi)=\sup\big\{
	|S_{m,0}\psi(\varpi,x)-S_{m,0}\psi(\varpi,y)|:
	x,y\in\mathscr E_\varpi,\ m<0,\ d^\varpi_{\varepsilon_0;m,0}(x,y)\leqslant1\big\}.
	\]
	Then $K_\psi^\pm(\varpi)=\max\{K_\psi(\varpi),K_\psi^-(\varpi)\}$ and $K_\psi^\pm=\int_\mathscr Q K_\psi^\pm(\varpi)\,d\mathbb P(\varpi)$. Thus
	\[
	\|\psi\|_{V^\pm}=\|\psi\|_{\mathbb P}+K_\psi^\pm,
	\, V^\pm(\varphi)=\{\psi\in\mathbf L(\mathscr Q,C(\mathscr X)):\|\psi\|_{V^\pm}<\infty\}.
	\]
	
	For each positive integer $n$ and each real $a$, the conditions $x,y\in\mathscr E_\varpi$, $d^\varpi_{\varepsilon;0,n}(x,y)\leqslant1$ and $|S_{0,n}\psi(\varpi,x)-S_{0,n}\psi(\varpi,y)|>a$ define a measurable set of triples $(\varpi,x,y)$. By measurable projection and a countable union over $n$, the event $\{K_\psi^{(\varepsilon)}>a\}$ is measurable. The same argument applies to $K_\psi^-$.

	\begin{lemma}\label{lem7.1}
		For $\psi\in V^{\pm}(\varphi)$, the function
		$p(t)=\Pi_\Phi(t\psi)$ is convex.
		If $p(t_0)<\infty$ for some
		$t_0\in\mathbb R$, then $p$ is finite and Lipschitz continuous on
		$\mathbb R$, with
		\(  |p(s)-p(t)|\leqslant |s-t|\,\|\psi\|_{\mathbb P},
		\, s,t\in\mathbb R.
		\)\end{lemma}
	
	\begin{proof}
		By the variational principle,
		\( p(t)=\sup\limits_{\mu\in K_{\mathscr E}}
		\left(h_\mu(\varphi)+t\int\psi\,d\mu\right).
		\)
		For each $\mu\in K_{\mathscr E}$ with finite entropy, the expression
		inside the supremum is affine in $t$. If the entropy is infinite,
		that expression is identically $+\infty$. Thus $p$ is convex.
		Moreover, since every $\mu\in K_{\mathscr E}$ has marginal $\mathbb P$, \(
		\left|\int\psi\,d\mu\right|\leqslant\|\psi\|_{\mathbb P}.
		\)
		It follows that
		$p(s)\leqslant p(t)+|s-t|\|\psi\|_{\mathbb P}$.
		If $p(t_0)<\infty$, then $p$ is finite everywhere.
		Interchanging $s$ and $t$, we can get the desired Lipschitz estimate.
	\end{proof}
	
	\begin{remark}
		Suppose $p$ is finite and $\mu_{t\psi}$ is an equilibrium state
		for $t\psi$. By the variational principle,
		\(
		p(s)\geqslant p(t)+(s-t)\int\psi\,d\mu_{t\psi}
		\qquad(s\in\mathbb R).
		\)
		Thus
		\(
		p'_-(t)\leqslant\int\psi\,d\mu_{t\psi}\leqslant p'_+(t).
		\)
		In particular, at every point of differentiability,
		$p'(t)=\int\psi\,d\mu_{t\psi}$. At a point where $p$ is twice
		differentiable, by convexity $p''(t)\geqslant0$. The analyticity of the expected pressure for uniformly expanding random maps under suitable assumptions on holomorphic parameter dependence, uniform H$\ddot{o}$lder bounds, and small imaginary parts was established in \cite[Theorem~9.17]{Ur3}. 
		
		The zero-temperature arguments below use the variational principle
		and the stated entropy hypotheses.
	\end{remark}

	In Propositions~\ref{pro7.1}, \ref{pro7.2}, \ref{pro7.6}, we assume that $\vartheta$ is invertible and ergodic with respect to $\mathbb P$. We use the terms Gibbs family and Gibbs state in the sense of \cite[Definition~3.1]{V.M.Gundlach2000}. An equilibrium state for $\psi$ is a measure in $ K_{\mathscr E}$ attaining the supremum in (7.1). We also impose the integrability hypothesis stated immediately before \cite[Corollary~3.3]{V.M.Gundlach2000}. In Section~2.3, for every $0<c\leqslant1/4$,
	\[
	\int_{\mathscr Q}\min\left\{n\in\mathbb N_+:
	\begin{array}{l}
		\alpha_i^{(4c\varepsilon_0)}(\vartheta^{\pm i}\varpi)
		\leqslant (c/2)\varepsilon_0(\vartheta^{\pm i}\varpi)\\
		\text{for both signs and every integer }i\ge n
	\end{array}\right\}\,d\mathbb P(\varpi)<\infty ,
	\]
	where the minimum of the empty set is $+\infty$. Indeed, $\alpha_n^{(4c\varepsilon_0)}(\varpi)$ decreases with $n$. The displayed minimum is therefore the first positive integer from which both inequalities $\ell(\vartheta^{\pm i}\varpi)\leqslant i$ in \cite[ Lemma~2.1(ii)]{V.M.Gundlach2000} hold with $\ell=\ell_{c\varepsilon_0/2}^{(4c\varepsilon_0)}$. %in the notation of [17, pp.~95, 101]..

	\begin{proposition}\cite[Proposition 3.6]{V.M.Gundlach2000}\label{pro7.1}
		Suppose that $\varphi$ is strongly expansive and satisfies $1$-specification. For every $\psi\in V^\pm(\varphi)$, there is a Gibbs family $\{\mu_\varpi\}$ depending measurably on $\varpi$. The measure defined by $d\mu(\varpi,x)=d\mu_\varpi(x)\,d\mathbb P(\varpi)$ is the unique Gibbs state for $\psi$. It is further $\Phi$-invariant and ergodic.   
	\end{proposition}
	\begin{proposition}\cite[Theorem 3.9]{V.M.Gundlach2000}\label{pro7.2}
		Let $\psi \in V^{ \pm}(\varphi)$ and suppose that $\varphi$ is strongly expansive, satisfies specification property and that
		$$\begin{aligned}
			&\int\left(K_{\psi}^{ \pm}\left(\vartheta^{L_{\frac{1}{4}}(\varpi)} \varpi\right)+K_{\psi}^{ \pm}\left(\vartheta^{-L_{\frac{1}{4}}(\varpi)} \varpi\right)\right.  \\&
			\left.+\sum_{-L_{\frac{1}{4}}(\varpi) \leq i<L_{\frac{1}{4}}(\varpi)}\left(\left\|\psi\left(\vartheta^{i} \varpi\right)\right\|_{\infty}+\log N_{\mathcal{E}_{\vartheta^{i} \varpi}}\left(\frac{1}{4} \varepsilon_{0}\left(\vartheta^{i} \varpi\right)\right)\right)\right) d \mathbb{P}(\varpi)<\infty,
		\end{aligned} $$ 
		Here $N_{\mathscr E_\varpi}(r)$ denotes the least number of open balls of radius $r/2$ needed to cover $\mathscr E_\varpi$. We use this convention throughout. Then the Gibbs state of Proposition \ref{pro7.1} serves as the unique equilibrium state for $\psi$.
		
	\end{proposition}
	
	\begin{proposition}\label{pro7.3}
		Let $\psi\in V^{\pm}(\varphi)$ and $t>1$. Then $t\psi\in
		V^{\pm}(\varphi)$. If $\psi$ satisfies the integrability condition
		of Proposition~\ref{pro7.2}, then so does $t\psi$.
	\end{proposition}
	\begin{proof}
		By definition,
		\[
		K_{t\psi}^{\pm}(\varpi)=tK_\psi^{\pm}(\varpi),
		\qquad \|t\psi_\varpi\|_\infty=t\|\psi_\varpi\|_\infty.
		\]
		Hence $\|t\psi\|_{V^{\pm}}=t\|\psi\|_{V^{\pm}}$.
		Let $I(\psi)$ denote the integral in Proposition~\ref{pro7.2}.
		Since $t>1$, we have
		\(
		I(t\psi)\leqslant tI(\psi)<\infty.
		\)
	\end{proof}
	
	Under the hypotheses of Proposition~\ref{pro7.2}, the preceding
	scaling property gives the equilibrium states $\mu_{t\psi}$ for
	every $t>1$. For the zero-temperature results below we explicitly
	assume finite pressure at some $t_0>1$, which yields a uniform
	upper bound on the fiber entropy of all admissible measures.

	Thus, the map $t \mapsto \mu_{t \psi}$, which will be investigated in this article, is well-defined. Moreover, for every $t>1$, the measure $\mu_{t\psi}$ has finite entropy and serves as both an equilibrium state and a Gibbs state.

	\begin{theorem}\label{thmm7.4}
		Let $\psi\in V^{\pm}(\varphi)$. Assume that for every $t>1$
		there exists an equilibrium state $\mu_{t\psi}\in K_{\mathscr E}$
		and that $\Pi_\Phi(t_0\psi)<\infty$ for some $t_0>1$.
		Then $\{\mu_{t\psi}\}_{t>1}$ admits at least one narrow accumulation
		point as $t\to\infty$. Moreover, every such accumulation point
		belongs to $\mathcal M_{\max,\mathscr E}(\psi)$.
	\end{theorem}
	\begin{proof}
		Set $a=\alpha_{\mathscr E}(\psi)$ and
		$H=\sup\limits_{\mu\in K_{\mathscr E}}h_\mu(\varphi)$.
		By the variational principle and the fixed marginal condition,
		\(  H\leqslant \Pi_\Phi(t_0\psi)+t_0\|\psi\|_{\mathbb P}<\infty.
		\)
		Choose $\nu\in\mathcal M_{\max,\mathscr E}(\psi)$ and let
		$\Delta_t=a-\int\psi\,d\mu_{t\psi}\geqslant0$. Then \(
		h_{\mu_{t\psi}}(\varphi)+t\int\psi\,d\mu_{t\psi}
		\geqslant h_\nu(\varphi)+ta.
		\)
		Consequently, $0\leqslant t\Delta_t
		\leqslant h_{\mu_{t\psi}}(\varphi)-h_\nu(\varphi)
		\leqslant H-h_\nu(\varphi).$
		Thus $\Delta_t\to0$ as $t\to\infty$. By compactness of
		$K_{\mathscr E}$, there exists a narrowly convergent subsequence
		along any sequence of times tending to infinity.
		Let $\mu_\infty$ be any such accumulation point, with
		$\mu_{t_n\psi}\to\mu_\infty$ narrowly for $t_n\to\infty$.
		Since the integral is continuous in the narrow topology, then
		\(\int\psi\,d\mu_\infty
		=\lim_{n\to\infty}\int\psi\,d\mu_{t_n\psi}
		=a.
		\)
		Hence $\mu_\infty\in\mathcal M_{\max,\mathscr E}(\psi)$.
	\end{proof}
	
	\begin{theorem}\label{pro7.5}
		Under the hypotheses of Theorem~\ref{thmm7.4}, assume that the
		fiber entropy map is upper semicontinuous on $K_{\mathscr E}$.
		Let $\mu_\infty$ be any narrow accumulation point of the
		equilibrium states $\mu_{t\psi}$ as $t\to\infty$.
		Then \begin{equation}\label{7.3}
			\begin{aligned}
				h_{\mu_\infty}(\varphi)=\lim_{t\to\infty}
				\Pi_\Phi(t\psi-t\alpha_{\mathscr E}(\psi))=\lim_{t\to\infty}h_{\mu_{t\psi}}(\varphi)=\max_{\nu\in\mathcal M_{\max,\mathscr E}(\psi)}
				h_\nu(\varphi).
			\end{aligned}
		\end{equation}
	\end{theorem}
	\begin{proof}
		By compactness of $\mathcal M_{\max,\mathscr E}(\psi)$ and
		upper semi-continuity of entropy,  we have that \(  h_*=\max\limits_{\nu\in\mathcal M_{\max,\mathscr E}(\psi)}
		h_\nu(\varphi).\)
		Let $a=\alpha_{\mathscr E}(\psi)$ and
		$\Delta_t=a-\int\psi\,d\mu_{t\psi}\geqslant0$.
		According to the variational principle and the identity
		$\Pi_\Phi(t\psi-ta)=\Pi_\Phi(t\psi)-ta$, we get \(  h_*\leqslant\Pi_\Phi(t\psi-ta)
		=h_{\mu_{t\psi}}(\varphi)-t\Delta_t
		\leqslant h_{\mu_{t\psi}}(\varphi).
		\)
		Choose $t_n\to\infty$ with
		$h_{\mu_{t_n\psi}}(\varphi)\to
		\limsup\limits_{t\to\infty}h_{\mu_{t\psi}}(\varphi)$.
		Passing to a further subsequence, suppose
		$\mu_{t_n\psi}\to\eta$ in the narrow topology.
		By Theorem~\ref{thmm7.4}, $\eta\in
		\mathcal M_{\max,\mathscr E}(\psi)$. Thus \(\limsup\limits_{t\to\infty}h_{\mu_{t\psi}}(\varphi)
		\leqslant h_\eta(\varphi)\leqslant h_*.
		\)
		Combining these inequalities,
		\[
		\lim_{t\to\infty}h_{\mu_{t\psi}}(\varphi)
		=\lim_{t\to\infty}\Pi_\Phi(t\psi-ta)=h_*.
		\]
		For any narrow accumulation point $\mu_\infty$, since $h$ is upper
		semi-continuity, $h_{\mu_\infty}(\varphi)\geqslant h_*$.
		By Theorem~\ref{thmm7.4}, $\mu_\infty$ is a maximizing measure,
		so 
		$h_{\mu_\infty}(\varphi)=h_*$.
	\end{proof}
	
	\subsection{Maximizing measures and the random subshift}
	In this subsection, we will consider an important class of bundle RDSs. Let $\mathscr{X}=\prod\limits_{i=-\infty}^{\infty}\tilde{\mathbb{N}}_{+}$ together with a metric $d$, where $\tilde{\mathbb{N}}_{+}=\mathbb{N}_{+}\cup\{\infty\}$ represents the compactification by a point of $\mathbb{N}_{+}=\{1,2,3,\cdots\}$ and for any $$x=(\cdots,x_{-1}, x_0,x_1,\cdots),y=(\cdots,y_{-1},y_0,y_1,\cdots)\in \mathscr{X},$$ $$d(x,y)=\sum\limits_{i=-\infty}^{\infty}2^{-|i|}|\frac{1}{x_i}-\frac{1}{y_i}|,$$ with convention $\frac{1}{\infty}=0$. It is straightforward to verify that $\mathscr{X}$ is a compact metric space. The mapping $\sigma: \mathscr{X} \to \mathscr{X}$ defined by $(\sigma x)_i=x_{i+1}$ is a continuous map and is referred to as the (left) shift. A random subshift refers to a bundle RDS in which $\varphi_\varpi$ represents the left shift and $\mathscr{E}$ is a measurable subset of $\OX$. This subset $\mathscr{E}$ is invariant under the skew product transformation $\Phi$ and features compact fibers $\mathscr{E}_\varpi\subset \mathscr{X}$.
	
	Our setup involves an $\mathbb{N}$-valued random variable $\ell=\ell(\varpi)>1$, the sets $S(\varpi)=\{1,\ldots,\ell(\varpi)\}$ and matrices $A_{\varpi}=\left(\alpha_{i j}(\varpi)\right), i \in S(\varpi), j \in S(\vartheta \varpi)$ with entries $\alpha_{i j}(\varpi) \in$ $\{0,1\}$ that depend measurably on $\varpi$. We define the shift spaces
	$$
	\mathscr{E}_{A}(\varpi)=\left\{x=\left(\cdots, x_{-1}, x_{0}, x_{1}, \ldots\right): \alpha_{x_{i} x_{i+1}}\left(\vartheta^{i} \varpi\right)=1,\ \forall i\in \mathbb{Z}\right\}
	$$
	which we assume to be nonempty, together with the left shifts $$\sigma: \mathscr{E}_{A}(\varpi) \rightarrow \mathscr{E}_{A}(\vartheta \varpi)\,\mbox{acting by} \,(\sigma x)_{i}=x_{i+1}.$$ Then the bundle RDS induced by the family $$\{\sigma:\mathscr{E}_{A}(\varpi)\rightarrow \mathscr{E}_{A}(\vartheta\varpi),\varpi\in\mathscr{Q}\}$$ is known as a random subshift of finite type. In the case where $\alpha_{ij}(\varpi)=1$ for all $i,j\in\mathbb{N}_+\times\mathbb{N}_+$ and all $\varpi\in \mathscr{Q}$, we obtain 
	$$\begin{aligned}
		\mathscr{E}_{\ell}(\varpi)&=\left\{x\in \mathscr{X}: 1\leqslant x_{i} \leqslant \ell(\vartheta^i\varpi),\ \forall i\in \mathbb{Z}\right\}\\&=\prod\limits_{i=-\infty}^{\infty}\{1,2,\cdots,\ell(\vartheta^i\varpi)\}=\prod\limits_{i=-\infty}^{\infty}S(\vartheta^i\varpi)\end{aligned}
	$$ and refer to it as a random full $\ell$-shift. We write$(\mathscr{E}, \sigma)$ for general subshifts $(\mathscr{E}_{\ell}, \sigma)$, which are characterized by $$\mathscr{E}=(\mathscr{E}(\varpi):\varpi\in\mathscr{Q}),\sigma:\mathscr{E}(\varpi)\rightarrow \mathscr{E}(\vartheta(\varpi)),\mathscr{E}(\varpi)\subset\mathscr{E}_\ell(\varpi).$$
	
	Assume that $$1<\int \log \ell d \mathbb{P}<\infty.$$ A subshift $(\mathscr{E}, \sigma)$ of $\left(\mathscr{E}_{\ell}, \sigma\right)$ are called topologically mixing, if there exists an $\mathbb{N}_{+}$-valued random variable $L=L(\varpi)<\infty,\, \mathbb{P}$-a.s. such that for all $$x=\left(x_{i}\right), y=\left(y_{i}\right) \in \mathscr{E}(\varpi)\,\mbox{and any}\,-\infty<m<n<\infty,$$ there exists $z \in \mathscr{E}(\varpi)$ satisfying $z_{i}=x_{i}$ when $m \leqslant i<n$ and $z_{i}=y_{i}$ when $i \geqslant n+L\left(\vartheta^{n} \varpi\right)$ and $i \leqslant m-L\left(\vartheta^{m} \varpi\right)$. If $$1<\int \log \ell d \mathbb{P}<\infty,$$ then a topologically mixing subshift satisfies specification (\cite[Proposition 4.1]{V.M.Gundlach2000}).
	
	A random directed graph $G=G(\varpi)$ is defined as a pair of $(\mathcal{V}(\varpi), \mathcal{W}(\varpi))$ where $\mathcal{V}(\varpi)=$ $\{1, \ldots, l(\varpi)\}$ denotes the vertices set and $\mathcal{W}(\varpi)$ denotes the set of directed edges. We introduce the sequence spaces $$\Xi(\varpi):=\{e=\left(\ldots e_{-1}, e_{0}, e_{1}, \ldots\right): e_{j} \in \mathcal{W}\left(\vartheta^{j} \varpi\right), t\left(e_{j}\right)=i\left(e_{j+1}\right)\,\mbox{ for all}\, \left.j\right\}$$ where $i(e)$ denotes the initial vertex and $t(e)$ the terminal vertex of each directed edge $e$. Two vertices $a \in \mathcal{V}(\varpi)$ and $b \in \mathcal{V}(\vartheta \varpi)$ may admit multiple connecting edges $e \in \mathcal{W}(\varpi)$ or no connecting edge at all. The graph $G$ can be partially encoded by the random matrix $\pi(\varpi)=\left(\pi_{k l}(\varpi)\right)$ with entries in $\{0,1\}$, satisfying $\pi_{i(e) t(e)}(\varpi)=1$ for every $e \in \mathcal{W}(\varpi)$. We further introduce a random alphabet $\mathcal{A}(\varpi):=\{1, \ldots, \ell(\varpi)\}$, together with a $\varpi$ measurable map $\mathcal{L}(\varpi): \mathcal{W}(\varpi) \rightarrow \mathcal{A}(\varpi)$ that assigns labels to edges. In general, $\mathcal{L}$ is many-to-one, meaning distinct edges may share the same label. The triple $\mathcal{G}=(G, \mathcal{A}, \mathcal{L})$ is termed a labeled random graph. We impose the integrability condition that $\log l, \log \ell$, and $\log |\mathcal{W}|$ are integrable where $|.|$ stands for set cardinality.
	The labeling map $\mathcal{L}$ induces a labeling of finite/infinite paths via the map $$\mathcal{L}_{\infty}(\varpi): \Xi(\varpi) \rightarrow \prod\limits_{i=-\infty}^{\infty} \mathcal{A}\left(\vartheta^{i} \varpi\right)$$ acting as $$\mathcal{L}_{\infty}(\varpi, \xi)=\left(\ldots, \mathcal{L}\left(\vartheta^{-1} \varpi, \xi_{-1}\right), \mathcal{L}\left(\varpi, \xi_{0}\right), \mathcal{L}\left(\vartheta \varpi, \xi_{1}\right), \ldots\right).$$ 
	Define $$\mathscr{X}_{\mathcal{G}}(\varpi)=\{x \in\prod\limits_{i=-\infty}^{\infty} \mathcal{A}\left(\vartheta^{i} \varpi\right): x=\mathcal{L}_{\infty}(\varpi, \xi)\,\mbox{ for some}\,\left.\xi \in \Xi(\varpi)\right\}$$ which forms a collection of the random $\ell$-shift space and carries the same metric defined earlier. The shift acts on paths in $\Xi(\varpi)$ and on their label sequences in $\mathscr X_{\mathcal G}(\varpi)$. The labeling map sends the first space onto the second and satisfies
	\[
	\sigma\mathcal L_\infty(\varpi,\xi)
	=\mathcal L_\infty(\vartheta\varpi,\sigma\xi),\qquad \xi\in\Xi(\varpi).
	\]The edge shift acting on $\mathscr{X}_{\mathcal{G}}$ turns it into a random subshift. A collection $\mathscr{X}$ of a random $\ell$-shift is termed a random sofic shift, if it can be represented as $\mathscr{X}=\mathscr{X}_{\mathcal{G}}$ for some labeled random graph $\mathcal{G}$.
	
	\begin{proposition}\cite[Corollary 4.5]{V.M.Gundlach2000}\label{pro7.6}
		Let $\mathcal G=(G,\mathcal A,\mathcal L)$ present a random sofic shift with nonempty fibers $\mathscr E_\varpi=\mathscr X_{\mathcal G}(\varpi)$. Assume that the associated edge shift on $\Xi$ is a topologically mixing random subshift of finite type with the mixing condition of Section~7.2 applied to edge sequences. Retain the assumptions on $\ell$, $l$ and $|\mathcal W|$ from Section~7.2. On the label shift use $\varepsilon_0(\varpi)=\ell(\varpi)^{-2}$ and $L_{1/4}$ from \cite[4.3]{V.M.Gundlach2000}. Under the hypotheses stated before Proposition~\ref{pro7.1} on this bundle, every $\psi\in V^\pm(\sigma)$ satisfying the integrability condition of Proposition~\ref{pro7.2} has a unique equilibrium state.
	\end{proposition}
	
	As an immediate consequence of Proposition \ref{pro7.6} and Theorem \ref{pro7.5}, we get the following result.
	
	\begin{corollary}
		Assume the hypotheses of Proposition~\ref{pro7.6} and that the
		base transformation is invertible and ergodic. Suppose that
		the fiber entropy map is upper semicontinuous on
		the admissible set $K_{\mathscr E}$ of the random sofic shift.
		Let $\mu_\infty$ be any narrow accumulation point of the equilibrium
		states $\mu_{t\psi}$ as $t\to\infty$. Then
		\(
		\begin{aligned}
			h_{\mu_\infty}(\sigma)
			=\lim_{t\to\infty}
			\Pi_\Phi(t\psi-t\alpha_{\mathscr E}(\psi))=\lim_{t\to\infty}h_{\mu_{t\psi}}(\sigma)=\max_{\nu\in\mathcal M_{\max,\mathscr E}(\psi)}
			h_\nu(\sigma).
		\end{aligned}
		\)
	\end{corollary}
	
	\subsection{Further problems}
	\begin{itemize}
		\item In section 3, we give the characterizations of the maximum ergodic
		average to the
		skew product $\Phi$. A dual representation of this value naturally leads to a notion of calibration, which played a key role in Contreras’ proof that maximizing measures
		are generically periodic orbits (see \cite{Co16}). In the following research, we will continue to give the  dual representation to the
		skew product 
		$\Phi$.
		\item  The prevalence of potentials with a unique maximizing measure was studied in \cite{MR4242318}. Is the set of potentials with a unique maximizing measure prevalent in $\mathbf L(\mathscr Q,C(\mathscr X))$? We will further investigate the possibility of establishing generic uniqueness of maximizing measures in the prevalent sense.
		
	\end{itemize}

	\bibliographystyle{abbrv}
	
	\bibliography{references}
	
\end{document}